\documentclass[11pt,english]{article}
\def\margin_comment#1{\marginpar{\sffamily{\tiny #1\par}\normalfont}}
\usepackage[backend=biber,style=numeric,sorting=nyt]{biblatex}
\usepackage{tikz}
\usetikzlibrary{arrows.meta,decorations.pathreplacing}
\usepackage[table]{xcolor}
\usepackage{amssymb,euscript}
\usepackage{amsmath,amssymb,amsthm}
\usepackage{amsfonts}
\usepackage{geometry}
\usepackage{fancyhdr}
\usepackage{stix}

\usepackage{lipsum}
\usepackage{graphicx}
\usepackage{color}

\usepackage{amssymb,euscript}
\usepackage{nicematrix}
\usepackage{amsfonts}
\usepackage{geometry}
\usepackage{babel}

\usepackage{setspace}
\usepackage{amsfonts}
\usepackage{arydshln}
\usepackage{dutchcal}
\usepackage{marginnote}
\usepackage[table]{xcolor}
\usepackage{tikz}
\usepackage[braket, qm]{qcircuit}
\usepackage{braids}
\usepackage{tikz}
\usetikzlibrary{braids}
\usepackage{graphicx}
\usepackage{rotating}
\usetikzlibrary{calc}
\usetikzlibrary{arrows}
\usepackage{circuitikz}
\usepackage{graphicx}
\usepackage{setspace}
\usepackage{color}
\usepackage{amsmath,amssymb,amsthm}
\usepackage{epsfig}
\usepackage{babel}
\usepackage{tikz}
\usepackage{amsmath}
\usepackage{tikz-cd}
\usetikzlibrary{matrix, calc, arrows}
\usepackage{tikz}
\usetikzlibrary{arrows,chains,matrix,positioning,scopes}
\usepackage{lipsum}
\usepackage{mathtools}
\usepackage{mathrsfs}
\usepackage{graphicx}
\usepackage{graphics}
\usepackage{setspace}
\usepackage{color}

\usetikzlibrary{trees}
\usetikzlibrary{arrows,shapes,automata,backgrounds,petri,positioning,scopes,matrix, calc, plothandlers,plotmarks,patterns}
\usepackage{enumerate}
\usepackage{float}
\usepackage{tikz-3dplot}
\usepackage{pgfplots}
\usepackage{tkz-graph}
\usetikzlibrary{braids,calc}
\usetikzlibrary{knots} 
\usetikzlibrary{intersections}
\GraphInit[vstyle = Normal]
\tikzset{
  LabelStyle/.style = {minimum width = 2em, 
                        text = red, font = \bfseries },
  VertexStyle/.append style = { inner sep=2pt,
                                font = \Large\bfseries, fill},
  EdgeStyle/.append style = {->, bend left} }

\newgeometry{left=2.7cm,right=2.7cm,top=2.5cm,bottom=2.5cm}

\makeatletter
\tikzset{join/.code=\tikzset{after node path={%
\ifx\tikzchainprevious\pgfutil@empty\else(\tikzchainprevious)%
edge[every join]#1(\tikzchaincurrent)\fi}}}
\makeatother
\tikzset{>=stealth',every on chain/.append style={join},
         every join/.style={->}}
\tikzstyle{labeled}=[execute at begin node=$\scriptstyle,
   execute at end node=$]
\usepackage{keyval}
\newlength\Colsep
\makeatletter
\define@key{columns@col}{T}[true]{\vspace{.5cm}}
\makeatother

\newenvironment{columns}[1][]
{\setkeys{columns@col}{#1}
	\noindent\begin{minipage}{\textwidth}}
	{\end{minipage}\vspace{.5cm}}

\newenvironment{column}[1]
{\begin{minipage}[t]{#1}}
	{\end{minipage}}

\newtheorem{thm}{Theorem}[section]
\numberwithin{equation}{section} 
\numberwithin{figure}{section} 
\theoremstyle{plain}
\newtheorem*{thm*}{Theorem}
\theoremstyle{definition}
\theoremstyle{plain}

\newtheorem*{defn*}{Definition}

\theoremstyle{plain}

\theoremstyle{plain} 

\theoremstyle{plain}

\newtheorem{prop}[thm]{Proposition} 
\theoremstyle{remark}
\newtheorem{ex}[thm]{Example}
\theoremstyle{remark}
\newtheorem{rem}[thm]{Remark}
\theoremstyle{plain}

\theoremstyle{plain}

\theoremstyle{plain}
\newtheorem{lem}[thm]{Lemma} 
\theoremstyle{definition}
\newtheorem{defn}[thm]{Definition}

\newtheorem*{acknowledgment*}{Addentum}

\theoremstyle{plain}
\newtheorem*{ex*}{Example}
\theoremstyle{plain}

\AtBeginDocument{
  
}
\newcommand*{\mat}{\mathbf}

\begin{document}
\doublespacing
\title{The Yang--Baxter Equation: Cabling, Tracy--Singh Products and Virtual Braid Representations}
\author{Fabienne Chouraqui}
\date{}
\maketitle
\begin{abstract}
We investigate the relationship between cabling and the Tracy–Singh product, two constructions of higher-dimensional solutions of the Yang–Baxter equation arising from braid theory and matrix theory, respectively. We show that the Tracy–Singh product admits a geometric interpretation in terms of virtual braids, leading to a notion of virtual cabling. We construct representations of virtual braid groups from Yang–Baxter operators and show that those associated with iterated Tracy–Singh products are equivalent to tensor powers of the original representations. In the context of quantum computing, we investigate the preservation of primitiveness and entanglement under classical cabling. Finally, we establish sufficient conditions for these representations to yield virtual link invariants and relate them to those obtained from iterated Tracy–Singh products.
\end{abstract}
\section{Introduction}

The Yang--Baxter equation (YBE) appears in several areas of mathematics and physics and establishes connections between different domains, such as braid theory, knot theory and quantum computing. An invertible solution of the YBE gives rise to a family of representations of the braid groups, from which, under certain additional conditions, invariants of knots and links can be constructed \cite{kassel,turaev}. Moreover, unitary solutions of the YBE can be viewed as quantum gates, whose entangling properties are of particular interest in quantum computing \cite{bryl,kauf-lo3,ZhangKauffmanGe2005}. The role of quantum entanglement in distinguishing knots through Yang--Baxter operators has also been investigated in \cite{entangle-knot}.The role of quantum entanglement in distinguishing knots through Yang--Baxter operators has also been investigated in \cite{entangle-knot}. Generalized Yang--Baxter equations have been used to construct multi-qubit braiding gates and generate entangled states \cite{rowell2010}.

The construction of new solutions of the YBE from known ones is therefore of interest from both an algebraic and a quantum computing perspective. In this paper, we consider two such constructions. The first, studied by Wenzl \cite{wenzl}, is based on the cabling of braids, an operation which consists in replacing each strand of a braid by several parallel strands. The second, studied in \cite{chou-quantum1,chou-quantum3,chou-quantum2}, is based on the Tracy--Singh (TS) product \cite{tracy} of matrices with the canonical block partition. Although these two constructions arise in different contexts, they both provide a way of constructing higher-dimensional solutions of the YBE. It is thus natural to ask whether there is a relationship between them and, if so, whether they preserve the same properties of the original operators.

To address these questions, we consider the diagrams describing the successive applications of operators on adjacent tensor factors, which we call their \emph{representing circuits}. In the unitary case, these are simply quantum circuits. We show that the representing circuits associated with classical cabling and the iterated TS product have the same structure, the difference lying in the replacement of certain Yang--Baxter operators by flip operators. Despite this similarity, the two constructions behave differently with respect to quantum entanglement. While the TS product preserves the entangling property of quantum gates \cite{chou-quantum1}, the situation is more subtle in the case of classical cabling. In the particular case of diagonal gates, we establish a necessary and sufficient condition for the preservation of this property.

The occurrence of flip operators in the representing circuits of iterated TS products suggests a connection with virtual braid theory. 
Virtual knot theory \cite{kamada-kamada2000,kauf-virtual} extends classical knot theory by allowing an additional type of crossing, called a \emph{virtual crossing}. By interpreting the flip operator as a virtual crossing, we obtain a geometric interpretation of the iterated TS product, which leads us to introduce a notion of virtual cabling. Although cabling operations have already been studied in connection with the simplicial structure of virtual pure braid groups \cite{bardakov-mikhailov-wu,bardakov-wu}, our construction arises from a different perspective, namely the geometric interpretation of the iterated TS product. We construct representations of virtual braid groups using Yang--Baxter operators and flip operators and show that the representations associated with virtual cabling coincide with those associated with iterated TS products. Furthermore, we establish that these representations are equivalent to tensor powers of the original representations.

Having constructed representations of virtual braid groups, a natural question is whether, as in the classical case, they can be used to obtain invariants of knots and links. Extensions of Turaev's construction \cite{turaev} to the virtual setting have been considered in \cite{kamada2004,kauffman-lambropoulou2006}. Using Kamada's formulation of the virtual Markov theorem \cite{kamada2004,kamada2007}, we establish explicit sufficient conditions under which the normalized traces associated with our representations are invariant under the virtual Markov moves. We illustrate this construction with a family of four-dimensional Yang--Baxter operators from the classification discussed in \cite{MaityEtAl2024}, yielding nontrivial invariants, and, in the case of virtual knots, establish a connection with Kauffman's odd writhe \cite{kauffman2004selflinking}. Finally, we show how the relationship between the representations associated with iterated TS products and the original representations extends to their link invariants: the former yield powers of the invariants associated with the latter.

The paper is organized as follows. In Sections 2 and 3, we recall the necessary background and describe the two constructions of Yang--Baxter operators. Section 4 is devoted to the relationship between classical cabling and the TS product, as well as to the preservation of quantum primitiveness and entanglement. In Section 5, we construct representations of virtual braid groups, introduce the notion of virtual cabling and study the associated virtually cabled representations. In Section 6, we establish sufficient conditions for obtaining virtual link invariants and illustrate our construction with a family of Yang--Baxter operators for which the resulting invariant of virtual knots is determined by Kauffman's odd writhe. Some of the proofs are given in the appendix.
\section{Preliminaries}
\subsection{Classical, cabled and virtual braids}
\label{subsec_braids} 
For $n \geq 2$, the \emph{$n$-strand braid group}, $B_n$, is defined by the following presentation: 
\vspace{-7pt}
\begin{equation}\label{eqn-braid-gp}
\operatorname{Gp}\langle \sigma_1, ..,\sigma_{n-1} \mid \sigma_i\sigma_{i+1}\sigma_i=\sigma_{i+1}\sigma_i\sigma_{i+1}\,;\,\sigma_i\sigma_j=\sigma_j\sigma_i, \mid i-j \mid\geq 2  \rangle
\end{equation} 
Let $B_{\infty}$ denote the infinite braid group generated by  $\sigma_1,\sigma_{2},...$, with the same relations as in $(\ref{eqn-braid-gp})$. Let $\sigma_i^{(f)}$, $f \in \mathbb{N}$,  be the braid obtained by replacing each single string in $\sigma_{i}$ by $f$ parallel strings, $\sigma_i^{(f)}$ is called the \emph{cabling} of $\sigma_i$. There exists an injective homomorphism $\varphi_f$  from $B_{\infty}$ to itself, by cabling, that is $\varphi_f(\sigma_{i})= \sigma_i^{(f)}$ \cite{wenzl}.  Composing $\varphi_f$  with a given representation $\rho$ of $B_{\infty}$  yields a new representation of $B_{\infty}$, called the \emph{cabled representation} of $B_{\infty}$.  As illustrated in Figure \ref{fig-ex-virtual-braid}, $\sigma_1^{(2)}=\sigma_2\sigma_1\sigma_3\sigma_2\, \in B_4$, and in the same way, $\sigma_1^{(3)}=\sigma_3(\sigma_2\sigma_4)(\sigma_1\sigma_3\sigma_5)(\sigma_2\sigma_4)\sigma_3 \,\in B_6$, for $\sigma_{1}\in B_2$.

Welded braids were introduced in 1997   in \cite{fenn-permut-gp},  virtual braids were introduced by L. Kauffman in 1999 (\cite{kauf-virtual}), and they have been intensively studied, as well as some other versions, in \cite{goussarov-polyac}, \cite{polyac},  \cite{vershinin1,vershinin2} and others. The two concepts are closely connected. Both the welded and the virtual braids are composed of two types of crossings: usual crossings (braids), and virtual crossings, denoted by a bullet, as illustrated:
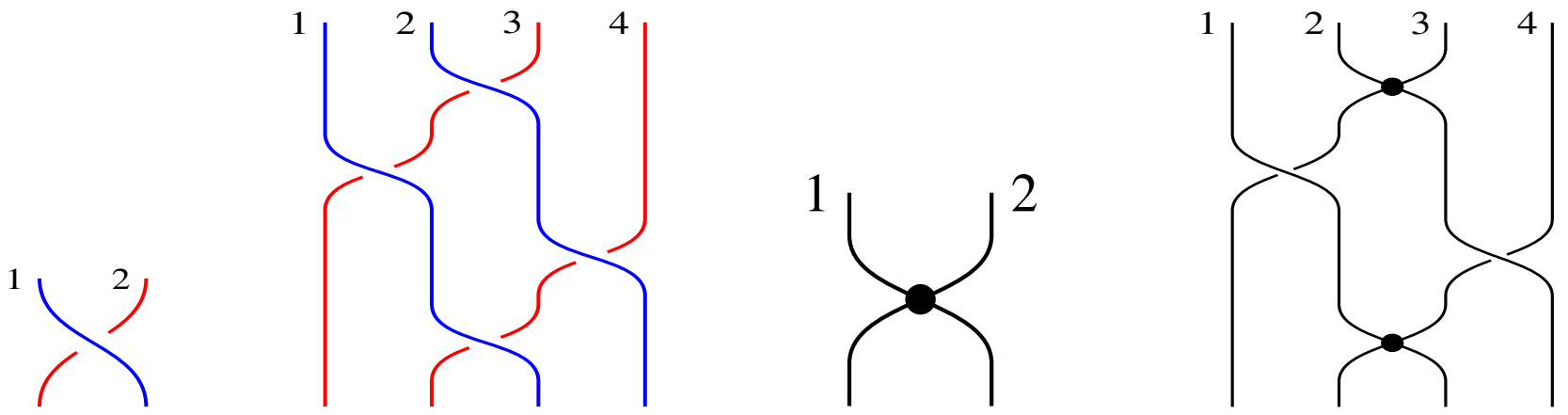
\begin{figure}[H]\label{fig-ex-virtual-braid}
	\centering
	\scalebox{0.75}[0.6]{ \begin{tikzpicture}
		\braid[line width=1pt, nudge factor=-0.25, control factor=0.75, number of strands=2,
		style strands={1}{blue}, style strands={2}{red}
		] (braid1) at (0,0) s_1;

		\foreach \i [evaluate=\i as \j using int(3-\i)] in {1,...,2} {
			\node[left, font=\small] at (braid1-\i-s) {\i};	}
		\end{tikzpicture}}
	\hspace{20pt}
	\scalebox{0.75}[0.6]{\begin{tikzpicture}
		\braid[line width=1pt, number of strands=4,
		style strands={1}{blue},
		style strands={2}{blue},
		style strands={3}{red},
		style strands={4}{red}
		] (braid) s_2 s_1 s_3 s_2; 
		
		\node[left] at (braid-1-s) {1};
		\node[left] at (braid-2-s) {2};
		\node[left] at (braid-3-s) {3};
		\node[left] at (braid-4-s) {4};
		\end{tikzpicture} }
	\hspace{20pt}
	\begin{tikzpicture}
	\pic[local bounding box=my braid,braid/.cd, 
	number of strands = 2,
	thick,
	name prefix=braid]
	{braid={ s_1}};
	\filldraw (intersection of braid-2-0--braid-2-1 and braid-1-0--braid-1-1) 
	circle[radius=0.1cm];
	\node[left] at (braid-1-s) {1};
	\node[right] at (braid-2-s) {2};
	\end{tikzpicture}
	\hspace{20pt}
	\scalebox{0.75}[0.6]{\begin{tikzpicture}
		\pic[local bounding box=my braid,braid/.cd, 
		number of strands = 4,
		thick,
		name prefix=braid]
		{braid={ s_2, s_1,s_3,s_2}};
		\filldraw (intersection of braid-2-0--braid-2-1 and braid-3-0--braid-3-1) 
		circle[red,radius=0.1cm];
		
	\filldraw (intersection of braid-1-3--braid-1-4 and braid-4-3--braid-4-4) 
	circle[red,radius=0.1cm];
			\node[left] at (braid-1-s) {1};
			\node[left] at (braid-2-s) {2};
		\node[left] at (braid-3-s) {3};
		\node[left] at (braid-4-s) {4};
		\end{tikzpicture}}
	\caption{From left to right,  the braid $\sigma_1\in B_2$,   its 2-cabling  $\sigma_1^{(2)}\in B_4$, the virtual braid $\tau_1\in VB_2$, and the virtual braid $\tau_2\sigma_1\sigma_3\tau_2\in VB_4$.}
\end{figure}
By analogy with the classical braid group, the virtual braid group, $VB_n$ is  defined by: 
\vspace{-7pt}
 \begin{gather}\label{eqn-pres-vbn}
VB_n=\;\operatorname{Gp}\langle \sigma_1, ..,\sigma_{n-1}, \tau_1, ..,\tau_{n-1} \mid\, \sigma_i\sigma_{i+1}\sigma_i=\sigma_{i+1}\sigma_i\sigma_{i+1}\;,\;\sigma_i\sigma_j=\sigma_j\sigma_i,\, \textrm{if} \, \mid i-j \mid\geq 2,\\
 \, \tau_{i}^2=1,\, \tau_{i+1}  \tau_{i}\tau_{i+1}=\tau_{i}\tau_{i+1}\tau_{i}\;, \;\tau_{i}\tau_{j}=\tau_{j}\tau_{i},\,\textrm{if} \, \mid i-j \mid\geq 2, \nonumber\\
\sigma_{i}\tau_{j}=\tau_{j}\sigma_{i},\,\textrm{if} \, \mid i-j \mid\geq 2, \;
\;\tau_{i} \tau_{i+1}\sigma_i\,=\,\sigma_{i+1}\tau_{i}\tau_{i+1} \nonumber\rangle 
\end{gather}
The relations in the first, second and third rows of (2.2) are called the braid group relations, the symmetric group relations and the mixed relations, respectively. We refer to \cite{kauf-virtual}, \cite{vershinin1} for more details and  to \cite{vershinin2} for a detailed graphical illustration of the defining relations of $VB_n$. The welded braid group $WB_n$ is the quotient of $VB_n$ obtained by imposing the additional mixed relations $\sigma_i\sigma_{i+1}\tau_i=\tau_{i+1}\sigma_i\sigma_{i+1}$, for $1\leq i\leq n-2$. 
\subsection{Preliminaries on the   Yang-Baxter equation  (YBE) and $R$-matrices}
\begin{defn} \cite[Ch.~VIII]{kassel} Let $V$ be a vector space over a field $\mathbb{F}$ (or a free module over a commutative ring $\mathbb{F}$). A linear automorphism $R$ of $V\otimes V$ is called an $R$-matrix (or a Yang--Baxter operator) if it satisfies the Yang--Baxter equation (YBE)
\vspace{-7pt}
\begin{equation}\label{eqn-ybe}
(R\otimes Id_V)(Id_V\otimes R)(R\otimes Id_V)
=(Id_V\otimes R)(R\otimes Id_V)(Id_V\otimes R)
\end{equation}
in the automorphism group of $V^{\otimes 3}$. This equation is also written as $R^{12}R^{23}R^{12}=R^{23}R^{12}R^{23}$.
\end{defn}
\begin{ex}\label{ex1-kaufman}(\cite{kauf-lo3}, \cite{dye} and \cite{kassel})  Let $R,\, R': V^{\otimes 2}\rightarrow V^{\otimes 2}$ be Yang-Baxter operators, with $\operatorname{dim}(V)=2$, and matrices
	$R=	\frac{1}{\sqrt{2}}\begin{pmatrix}
	1& 0 & 0 & 	1\\
	0 &	1& -	1& 0 \\
	0 &	1& 	1&0 \\
	-	1 &0 & 0 &	1 \\
	\end{pmatrix}$ and 
	$R'=\begin{pmatrix}
2& 0 & 0 & 	0\\
	0 &0 & 1 & 0 \\
	0 &	1 & 1.5&0 \\
0&0 & 0 &	2\\
	\end{pmatrix}$.
\vspace{2mm}	
We consider the basis $\{e_i\otimes e_j\mid 1\leq i,j\leq n\}$ of $V\otimes V$ ordered lexicographically. Note that $R$ is a unitary matrix, whereas $R'$ is not unitary.
\end{ex}
Any $R$-matrix $R$  on $V\otimes V$ yields a family of representations of the braid groups $B_n$:
\vspace{-7pt}
\begin{gather}\label{eqn-rho}
\rho_n^{R}:\,B_n\rightarrow \operatorname{GL}(V^{\otimes n})\\
\sigma_j \mapsto \, R_j \nonumber\\
\textrm{where}\, R_j\,=\, (Id_d)^{\otimes\, j-1}\,\, \otimes \,\, R\,\, \otimes \,\,(Id_d)^{\otimes\, n- j-1} \,\, \textrm{and}\, \,\sigma_{1},\sigma_{2},...,\sigma_{n-1}\,\, \textrm{are generators of} \,\,B_n. \nonumber
\end{gather}
\begin{defn}\cite{turaev}
	Let $R: V^{\otimes 2}\rightarrow V^{\otimes 2}$ be a  $R$-matrix. 	Let $\mu \in  \operatorname{End}(V)$.   Let $\rho_n^{R}$ be  defined as in  $(\ref{eqn-rho})$.
	A pair $(R,\mu)$ is an \emph{enhanced YBE pair} 	if
	\begin{enumerate}[(i)]
		\item $R$ commutes with $\mu \otimes\mu$
		\item $\operatorname{Tr}_2(R\circ\mu^{\otimes 2} )\,=\,\alpha\beta \mu$,  $\operatorname{Tr}_2(R^{-1}\circ \mu^{\otimes 2})\,=\,\alpha^{-1}\beta \mu$, where $\alpha,\beta$ are invertible elements and $\operatorname{Tr}_2$ denotes  the partial trace over the second factor.
	\end{enumerate}  
\end{defn}
By Alexander's theorem, every oriented link is isotopic to the trace closure of a braid $b$  \cite{alexander1923}. Using that fact,   V. Turaev  shows in \cite{turaev},    that  if $(R,\mu)$  is an enhanced YBE pair, then there is an  appropriately normalized trace ($I_{R}(b)$, $b \in B_n$) of the representations $\rho_n^{R}$,   that   yields a link invariant: 
\vspace{-7pt}
\begin{gather}
I_{R}(b)\,=\,\alpha^{-\epsilon(b)}\,\beta^{-n}\;\operatorname{Tr}(\rho_n^{R}(b)\circ\mu^{\otimes n})\label{eqn-formula-inv}
\end{gather}
The homomorphism $\epsilon: B_n \rightarrow\mathbb{Z}$, called the exponent map,  sends the generators $\sigma_1,...,\sigma_{n-1}$ to 1. Turaev's link  invariant   is a generalisation  of the Jones link invariant. Indeed, for  a specific  enhanced YBE pair with coefficients in $\mathbb{Z}[\sqrt{t},\, \frac{1}{\sqrt{t}}]$, 
  $(\ref{eqn-formula-inv})$ gives the Jones polynomial (up to some normalisation).
\subsection{The Tracy--Singh product (TS product)}
We recall the definition of the TS product and the properties that will be used throughout the paper. For further properties and examples, we refer to \cite{hyland,liu,commut,tracy,tracy-jina,neud,chou-quantum1,chou-quantum2}.\\
Let $A$ and $B$ be matrices of sizes $m\times n$ and $p\times q$, respectively, partitioned into blocks $A_{ij}$ of size $m_i\times n_j$ and $B_{kl}$ of size $p_k\times q_l$. The Tracy--Singh (or block Kronecker) product is defined by
\vspace{-7pt}
$$A\boxtimes B=((A_{ij}\otimes B_{kl})_{kl})_{ij}.$$
The resulting matrix has size $mp\times nq$, with blocks $A_{ij}\otimes B_{kl}$ of size $m_ip_k\times n_jq_l$. When both matrices are regarded as single blocks, the TS product coincides with the Kronecker product. The TS product is associative and, for matrices with compatible sizes and block partitions, satisfies the multiplicative property $(A\boxtimes B)(C\boxtimes D)=(AC)\boxtimes(BD).$ In particular, for invertible matrices with compatible square block partitions, $(A\boxtimes B)^{-1}=A^{-1}\boxtimes B^{-1}$.

Recall that the \emph{commutation matrix} $K_{mn}$ is defined by $K_{mn}=\sum_{i=1}^{m}\sum_{j=1}^{n}E_{ij}\otimes E_{ij}^{t},$
where $E_{ij}$ is the elementary matrix of size $m\times n$. It satisfies $K_{mn}(x\otimes y)=y\otimes x$ for $x\in\mathbb{F}^n$ and $y\in\mathbb{F}^m$, and $K_{mn}^{-1}=K_{nm}$. For a matrix $A$ of size $n^2\times p^2$, we call the partition of $A$ into an $n\times p$ array of blocks of size $n\times p$ its \emph{canonical block partition}. With respect to this partition, the TS product is related to the Kronecker product:
\begin{prop}[\cite{neud,commut,tracy-jina}]\label{prop-box-cd-tensor-cd}
Let $A$ and $B$ be matrices of sizes $n^2\times p^2$ and $m^2\times q^2$, respectively, with their canonical block partitions. Then $A\boxtimes B=
(\mat{I}_{n}\otimes K_{mn}\otimes\mat{I}_{m})
(A\otimes B)
(\mat{I}_{p}\otimes K_{pq}\otimes\mat{I}_{q})$.\\
\noindent If $A$ and $B$ are square matrices, then $A\boxtimes B$ and $A\otimes B$ are conjugate by a permutation matrix.
\end{prop}
\subsection{Quantum gates and entanglement}
We recall some basic notions of quantum computing. For a more detailed account, we refer to \cite{book-quantum1,book-quantum2}.\\
Let $\mathbb{C}^d$ be the $d$-dimensional Hilbert space with orthonormal basis $\{|0\rangle,\ldots,|d-1\rangle\}$. A \emph{qudit (qubit)} is a unit vector in $\mathbb{C}^d$ ($\mathbb{C}^2$), and an \emph{$n$-qudit ($n$-qubit)} is a unit vector in $(\mathbb{C}^d)^{\otimes n}$ ( $(\mathbb{C}^2)^{\otimes n}$).
\begin{defn}\label{defn-qudit-decomposable}
An $n$-qudit state $|\phi\rangle$ is \emph{decomposable} if $|\phi\rangle=|\phi_1\rangle\otimes\cdots\otimes|\phi_n\rangle$, where $|\phi_i\rangle\in\mathbb{C}^d$ for $1\leq i\leq n$. Otherwise, it is \emph{entangled}.
\end{defn}
\noindent
An \emph{$n$-qudit gate} is a unitary operator on $(\mathbb{C}^d)^{\otimes n}$. The circuit representations of two-qudit gates of the form $R$ and $S\otimes T$ are illustrated, respectively, by
$
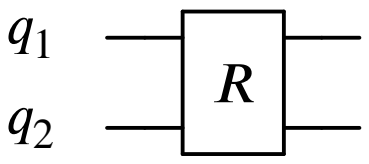
\Qcircuit @C=0.25cm @R=.25cm {
&	\tiny{q_1}&&&\qw  & \multigate{1}{R }& \qw& \qw\\
&	\tiny{q_2}&&&\qw & \ghost{R} & \qw & \qw\\}$
and
$
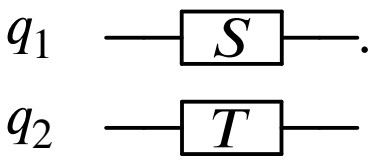
\Qcircuit @C=0.25cm @R=.25cm {
	&	\tiny{q_1}&&&\qw  & \multigate{0}{S }& \qw & \qw\\
	&	\tiny{q_2}&&&\qw & \multigate{0}{T }& \qw & \qw\\}$. A unitary $R$-matrix on $(\mathbb{C}^d)^{\otimes 2}$ is called a \emph{YBE gate}.
\begin{defn}[\cite{bryl}]
A two-qudit gate $L$ is \emph{primitive} if it maps every decomposable two-qudit state to a decomposable state. Otherwise, it is said to be \emph{imprimitive} or \emph{entangling}.
\end{defn}
Thus, an entangling gate is a gate that maps at least one decomposable state to an entangled state. The controlled-NOT (CNOT) gate is a well-known example of an entangling two-qubit gate that is not a YBE gate. The following characterization  will be used in Section~\ref{subsec-cabling-ts}.
\begin{thm}[\cite{bryl}]\label{thm-bryl-criteria}
Let $P$ denote the flip operator on $(\mathbb{C}^d)^{\otimes 2}$. A two-qudit gate $L$ is primitive if and only if
$L=L_1\otimes L_2$ or $L=(L_1\otimes L_2)P$, 
for some one-qudit gates $L_1$ and $L_2$.
\end{thm}
We refer to primitive gates of the form $L_1\otimes L_2$ and $(L_1\otimes L_2)P$ as primitive gates of the first and second kinds, respectively. Using this characterization and the classification of unitary solutions of the YBE given in \cite{dye}, the authors of \cite{kauf-lo3} determine which two-qubit YBE gates are entangling. In particular, the YBE gate $R$ from Example~\ref{ex1-kaufman} is entangling.
\section{Methods of construction of new $R$-matrices and YBE gates }
Throughout the paper, we call an invertible solution of the YBE an $R$-matrix. When $R$ is unitary, we call it a YBE gate. We denote by  $c$  a general two-qudit gate, not necessarily satisfying the YBE. Additionally, braid multiplication and composition of operators follow the standard right-to-left convention. 
\subsection{Cabling of $R$-matrices and YBE gates}
\begin{figure}[H]
	\centering
	\scalebox{0.75}[0.6]{ \begin{tikzpicture}
		\braid[ line width=1pt, nudge factor=-0.25, control factor=0.75, number of strands=3,
		style strands={1}{blue}, style strands={2}{red}
		] (braid) at (0,0) s_1;
		\node[left] at (braid-1-s) {1};
		\node[left] at (braid-2-s) {2};
		\node[right] at (braid-3-s) {3};
		\end{tikzpicture}}
	\hspace{20pt}
	\scalebox{0.75}[0.6]{\begin{tikzpicture}
		\braid[line width=1pt, number of strands=6,
		style strands={1}{blue},
		style strands={2}{blue},
		style strands={3}{red},
		style strands={4}{red},
		style strands={5}{},
		style strands={6}{}
		] (braid) s_2 s_1 s_3 s_2;
		\node[left] at (braid-1-s) {1};
		\node[left] at (braid-2-s) {2};
		\node[left] at (braid-3-s) {3};
		\node[left] at (braid-4-s) {4};
		\node[left] at (braid-5-s) {5};
		\node[left] at (braid-6-s) {6};
		\end{tikzpicture}}
	\hspace{20pt}
	\scalebox{0.75}[0.6]{ \begin{tikzpicture}
		\braid[line width=1pt, nudge factor=-0.25, control factor=0.75, number of strands=3,
		style strands={1}{}, style strands={2}{blue}, style strands={3}{red}
		] (braid) at (0,0) s_2;
		\node[left] at (braid-1-s) {1};
		\node[left] at (braid-2-s) {2};
		\node[left] at (braid-3-s) {3};
		\end{tikzpicture}}
	\hspace{20pt}
	\scalebox{0.75}[0.6]{\begin{tikzpicture}
		\braid[line width=1pt, number of strands=6,
		style strands={1}{},
		style strands={2}{},
		style strands={3}{blue},
		style strands={4}{blue},
		style strands={5}{red},
		style strands={6}{red}
		] (braid) s_4 s_3 s_5 s_4;
		\node[left] at (braid-1-s) {1};
		\node[left] at (braid-2-s) {2};
		\node[left] at (braid-3-s) {3};
		\node[left] at (braid-4-s) {4};
		\node[left] at (braid-5-s) {5};
		\node[left] at (braid-6-s) {6};
		\end{tikzpicture}}
	\caption{From the left: $\sigma_1\in B_3$, its 2-cabling $\sigma_1^{(2)}=\sigma_2\sigma_1\sigma_3\sigma_2\in B_6$; $\sigma_2\in B_3$, $\sigma_2^{(2)}=\sigma_4\sigma_3\sigma_5\sigma_4\in B_6$.}
	\label{fig-2cabling-sigma1-sigma2}
\end{figure}
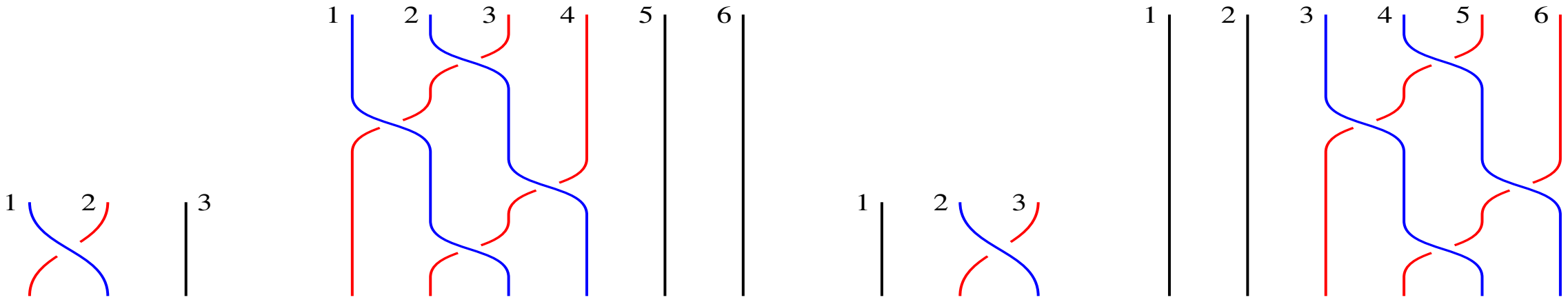

A construction of new $R$-matrices from known ones, based on the cabling of braids, is given in \cite{wenzl}. Let $R$ be an $R$-matrix on $V\otimes V$ and let $R_j$ be defined as in (\ref{eqn-rho}). For $f\geq 2$, the operator defined by:
\vspace{-7pt}
\begin{equation}\label{eqn-formula-cabling-R}
R_j^{(f)}=(R_{jf}R_{jf+1}\cdots R_{(j+1)f-1})\,
(R_{jf-1}R_{jf}\cdots R_{(j+1)f-2})\,
\cdots\,
(R_{(j-1)f+1}R_{(j-1)f+2}\cdots R_{jf})
\end{equation}
is the operator associated with the cabling $\sigma_j^{(f)}$, as illustrated in Figure~\ref{fig-2cabling-sigma1-sigma2}. Geometrically, $R_j^{(f)}$ is obtained from the diagram of $\sigma_j^{(f)}$ by replacing each crossing $\sigma_i$ by $R_i$: $R_1^{(2)}=R_2R_1R_3R_2$ and $R_2^{(2)}=R_4R_3R_5R_4$.

We denote by $R^{(f)}$ the operator on $V^{\otimes f}\otimes V^{\otimes f}$ obtained from (\ref{eqn-formula-cabling-R}) for $j=1$ and $n=2$, and call it the $f$-cabling of $R$. For instance, the $2$-cabling of $R$ is $R^{(2)}=(I_d\otimes R\otimes I_d)(R\otimes R)(I_d\otimes R\otimes I_d)$ (Fig.\ref{fig-circuit-cabling-ts}).\\
Setting $W=V^{\otimes f}$, we have, for every $1\leq j\leq n-1$, $R_j^{(f)}=Id_W^{\otimes(j-1)}\otimes R^{(f)}\otimes Id_W^{\otimes(n-j-1)}$.\\
In \cite{wenzl}, Wenzl proves $R^{(f)}$ satisfies,  for every $1\leq j\leq n-2$, the equation
$R_j^{(f)}R_{j+1}^{(f)}R_j^{(f)}
=R_{j+1}^{(f)}R_j^{(f)}R_{j+1}^{(f)}$, that is   $R^{(f)}$ is an $R$-matrix on $W\otimes W$. Moreover, since cabling preserves unitarity, the cabling of a YBE gate is also a YBE gate.
\subsection{The Tracy-Singh product of $R$-matrices and of YBE gates}
The Tracy-Singh product (TS)  can be applied on any two matrices with any block partition. Yet, when applied to $R$-matrices with the   canonical block partition,   the TS like the cabling process,  is an efficient tool to produce new $R$-matrices and YBE gates from old ones. Indeed, in  \cite{chou-quantum1}, we prove that  if $R$ and $R'$ are $R$-matrices, then $R\boxtimes R'$  is also a  $R$-matrix.  Note that in the case of the cabling, as defined in \cite{wenzl},  the input can only be a  single $R$-matrix, while in  the TS, the input may be two different  $R$-matrices or  a single one. More precisely:
\begin{thm} \cite{chou-quantum1,chou-quantum2} \label{thm-general-ts}
	Let $c,\,c': (\mathbb{C}^d)^{ \otimes 2}\rightarrow (\mathbb{C}^d)^{ \otimes 2}$ be  linear (operators) automorphisms.\\
	Let $c \boxtimes c':\, (\mathbb{C}^{d^2})^{ \otimes 2}\rightarrow (\mathbb{C}^{d^2})^{ \otimes 2}$ be the   linear (operator) automorphism obtained from  $c \boxtimes c'$, the   TS product of $c$ and $c'$  with the canonical  block partition for both matrices.
	\begin{enumerate}[(i)]
		\item If $c$ and $c'$  are unitary, then $c\boxtimes c'$ is also unitary.
		\item  If $c$ and $c'$ are $R$-matrices, then $c\boxtimes c'$  is also a  $R$-matrix. 
		\item If	 $(c,\mu)$ and $(c',\eta)$ are   enhanced  YBE pairs, then $(c \boxtimes c', \mu \otimes \eta)$ is  an enhanced  YBE.
	\end{enumerate}
\end{thm}
\section{Connections between cabling and the TS product}\label{subsec-cabling-ts}
In this section, we establish a relationship between classical cabling and the iterated TS product and investigate their respective behaviour with regard to quantum entanglement. To this end, we consider diagrams describing the successive applications of operators on adjacent tensor factors. We call such a diagram a \emph{representing circuit} $\mathcal{C}$ of the corresponding operator. In the unitary case, it is a quantum circuit.
\subsection{Circuit representations of cabling and the TS product}
We begin by comparing the representing circuits of $R^{(f)}$ and $\boxtimes^f R$ for $f=2,3$. From \cite{chou-quantum2}, we have $R\boxtimes R'=P_2(R\otimes R')P_2$, where $P$ denotes the flip operator. Thus, for  $f=2$ and $f=3$, we have
\vspace{-20pt}
\begin{gather*}
R^{(2)}=R_2(R\otimes R)R_2,\qquad \boxtimes^2 R=P_2(R\otimes R)P_2\\
R^{(3)}=R_3(R_2R_4)(R^{\otimes 3})(R_2R_4)R_3,\qquad
\boxtimes^3 R=P_3(P_2P_4)(R^{\otimes 3})(P_2P_4)P_3.
\end{gather*}
Their representing circuits are illustrated in Fig.\ref{fig-circuit-cabling-ts}-\ref{fig-circuit-cabling-ts-3}, where
$\Qcircuit @C=0.25cm @R=.25cm {
	&\qw\link{1}{1} & \link{1}{-1} & \qw \\
	&\qw\link{-1}{1} & \link{-1}{-1} & \qw
}$
represents the flip $P$:
\begin{figure}[H]
\begin{columns}
	\begin{column}{.5\textwidth}
	\scalebox{0.99}[0.9]{	$	\Qcircuit @C=0.25cm @R=.25cm {
	& \text{\tiny $q_1$} & & \qw & \qw & \qw & \qw&\qw & \qw & \qw & \qw &\multigate{1}{R}& \qw& \qw & \qw & \qw & \qw & \qw & \qw & \qw& \qw\\
	& \text{\tiny $q_2$}  &  & \qw& \qw &\multigate{1}{R}& \qw & \qw & \qw & \qw & \qw & \ghost{R} &\qw &\qw&\qw& \qw& \multigate{1}{R} & \qw & \qw & \qw & \qw& \qw  \\
	& \text{\tiny $q_3$}  &  & \qw& \qw & \ghost{R}& \qw & \qw & \qw & \qw & \qw &\multigate{1}{R}  & \qw & \qw              & \qw& \qw &\ghost{R}& \qw & \qw & \qw & \qw  \\
	& \text{\tiny $q_4$}  &  & \qw & \qw & \qw & \qw&\qw& \qw & \qw & \qw &\ghost{R} & \qw& \qw    & \qw & \qw & \qw& \qw   & \qw &  \qw& \qw & \qw\\
}$	}
\end{column}
	\begin{column}{.5\textwidth}
	\scalebox{0.99}[0.9]{	$\Qcircuit @C=0.25cm @R=.25cm {
	& \text{\tiny $q_1$} & & \qw & \qw & \qw & \qw&\qw & \qw & \qw & \qw &\multigate{1}{R}& \qw& \qw & \qw & \qw & \qw & \qw & \qw & \qw& \qw\\
	& \text{\tiny $q_2$}  &  & \qw& \qw &\qw\link{1}{1} & \link{1}{-1} & \qw & \qw & \qw & \qw & \ghost{R} &\qw &\qw&\qw& \qw& \qw\link{1}{1} & \link{1}{-1} & \qw & \qw & \qw& \qw  \\
	& \text{\tiny $q_3$}  &  & \qw& \qw &\qw\link{-1}{1} & \link{-1}{-1} & \qw & \qw & \qw & \qw &\multigate{1}{R}  & \qw & \qw              & \qw& \qw &\qw\link{-1}{1} & \link{-1}{-1} & \qw & \qw & \qw  \\
	& \text{\tiny $q_4$}  &  & \qw & \qw & \qw & \qw&\qw& \qw & \qw & \qw &\ghost{R} & \qw& \qw    & \qw & \qw & \qw& \qw   & \qw &  \qw& \qw & \qw\\
}$}
\end{column}
	\caption{Representing circuits of $R^{(2)}$ (left) and $\boxtimes^2 R$ (right).}
	\label{fig-circuit-cabling-ts}
\end{columns}
\end{figure}

\begin{figure}[H]
	\begin{columns}
		\begin{column}{.35\textwidth}
				$	\Qcircuit @C=0.2cm @R=.2cm {
				& \text{\tiny $q_1$} && \qw &\qw & \qw & \qw & \qw & \qw&\qw & \qw & \qw & \qw &\multigate{1}{R}& \qw& \qw & \qw & \qw & \qw & \qw & \qw & \qw& \qw\\
				& \text{\tiny $q_2$}&& \qw & \qw & \qw& \qw &\multigate{1}{R}& \qw & \qw & \qw & \qw & \qw & \ghost{R} &\qw &\qw&\qw& \qw& \multigate{1}{R} & \qw & \qw & \qw & \qw& \qw  \\
				& \text{\tiny $q_3$}&& \qw & \multigate{1}{R} & \qw& \qw & \ghost{R}& \qw & \qw& \qw & \qw & \qw &\multigate{1}{R}  & \qw & \qw              & \qw& \qw &\ghost{R}& \qw & \qw & \multigate{1}{R} & \qw & \qw  \\
				& \text{\tiny $q_4$}&& \qw & \ghost{R} & \qw & \qw& \multigate{1}{R}& \qw&\qw& \qw & \qw & \qw &\ghost{R} & \qw& \qw    & \qw & \qw & \multigate{1}{R} & \qw   & \qw &  \ghost{R}& \qw & \qw\\
				& \text{\tiny $q_5$}&& \qw & \qw & \qw& \qw & \ghost{R}& \qw & \qw& \qw & \qw & \qw &\multigate{1}{R}  & \qw & \qw              & \qw& \qw &\ghost{R}& \qw & \qw & \qw & \qw & \qw  \\
				& \text{\tiny $q_6$}&& \qw & \qw & \qw & \qw & \qw & \qw&\qw& \qw & \qw & \qw &\ghost{R} & \qw& \qw    & \qw & \qw & \qw& \qw   & \qw &  \qw& \qw & \qw\\
			}$
		\end{column}
		\hspace{80pt}
		\begin{column}{.35\textwidth}
			$\Qcircuit @C=0.2cm @R=.2cm {
				& \text{\tiny $q_1$} && \qw	& \qw &\qw & \qw & \qw & \qw & \qw&\qw & \qw & \qw & \qw &\multigate{1}{R}& \qw& \qw & \qw & \qw & \qw & \qw & \qw & \qw& \qw& \qw& \qw\\
				& \text{\tiny $q_2$} && \qw& \qw & \qw & \qw& \qw &\qw\link{1}{1} & \link{1}{-1} & \qw & \qw & \qw & \qw & \ghost{R} &\qw &\qw&\qw& \qw& \qw\link{1}{1} & \link{1}{-1} & \qw & \qw & \qw& \qw  & \qw& \qw\\
				& \text{\tiny $q_3$} && \qw& \qw\link{1}{1} & \link{1}{-1}  & \qw& \qw &\qw\link{-1}{1} & \link{-1}{-1} & \qw& \qw & \qw & \qw &\multigate{1}{R}  & \qw & \qw              & \qw& \qw &\qw\link{-1}{1} & \link{-1}{-1} & \qw & \qw & \qw\link{1}{1} & \link{1}{-1} & \qw& \qw  \\
				& \text{\tiny $q_4$} && \qw& \qw\link{-1}{1} & \link{-1}{-1}  & \qw& \qw &\qw\link{1}{1} & \link{1}{-1} & \qw&\qw& \qw & \qw &\ghost{R} & \qw& \qw    & \qw & \qw & \qw\link{1}{1} & \link{1}{-1} & \qw   & \qw &  \qw\link{-1}{1} & \link{-1}{-1}& \qw& \qw \\
				& \text{\tiny $q_5$} && \qw& \qw & \qw & \qw& \qw &\qw\link{-1}{1} & \link{-1}{-1} & \qw& \qw & \qw & \qw &\multigate{1}{R}  & \qw & \qw              & \qw& \qw &\qw\link{-1}{1} & \link{-1}{-1} & \qw & \qw & \qw & \qw & \qw& \qw\\
				& \text{\tiny $q_6$} && \qw& \qw & \qw & \qw & \qw & \qw&\qw& \qw & \qw & \qw & \qw &\ghost{R} & \qw& \qw    & \qw & \qw & \qw& \qw   & \qw &  \qw& \qw & \qw& \qw& \qw\\
			}$
		\end{column}
		\caption{Representing circuits of $R^{(3)}$ (left) and $\boxtimes^3 R$ (right).}
		\label{fig-circuit-cabling-ts-3}
	\end{columns}
\end{figure}
In the representing circuits of $R^{(f)}$ and $\boxtimes^f R$, we call all the operators except the $f$ central operators the \emph{peripheral operators}. The similarity observed in the cases $f=2,3$ extends to arbitrary $f$, as shown in the following proposition, whose proof is given in the Appendix.
\begin{prop}\label{prop-ts-cabling-same-circuit}
Let $R$ be an arbitrary $R$-matrix. Then, for every $f\geq 2$, the representing circuits of $R^{(f)}$ and $\boxtimes^f R$ have the same form, with peripheral operators $R$ in the former and $P$ in the latter. That is,
\begin{gather}
R^{(f)}=R_f\,(R_{f-1}R_{f+1})\,(R_{f-2}R_fR_{f+2})\,\cdots\,(R^{\otimes f})\,\cdots\,(R_{f-2}R_fR_{f+2})\,(R_{f-1}R_{f+1})\,R_f
\label{eqn-formula-TS-R}\\
\boxtimes^f R=P_f\,(P_{f-1}P_{f+1})\,(P_{f-2}P_fP_{f+2})\,\cdots\,(R^{\otimes f})\,\cdots\,(P_{f-2}P_fP_{f+2})\,(P_{f-1}P_{f+1})\,P_f.
\label{eqn-ts-f}
\end{gather}
In both formulas, the peripheral layers are taken up to the layer containing $f-1$ operators.\\
In particular, for $R=P$, the two constructions coincide.
\end{prop}
\subsection{Cabling and quantum entanglement}
In this subsection, we investigate whether classical cabling, like the TS product, preserves primitiveness and the entangling property of quantum gates. To this end, we extend the definition of cabling to an arbitrary two-qudit gate $c$ on $V\otimes V$, where $V=\mathbb{C}^d$, using the same formula as for $R^{(f)}$ in Equation (\ref{eqn-formula-cabling-R}). For instance, $c^{(2)}=c_2c_3c_1c_2$. Note that when $c$ does not satisfy the YBE, this definition depends on the particular choice of braid word in that equation.

Both $\boxtimes^f c$ and $c^{(f)}$ can be considered either as $2f$-qudit gates on $V^{\otimes 2f}$ or as two-qudit gates on $W\otimes W$, where $W=V^{\otimes f}$. Throughout this subsection, primitiveness and entanglement are considered with respect to the latter bipartition. We first recall the following result concerning the preservation of these properties under the TS product.
\begin{thm}[\cite{chou-quantum1}]\label{thm-general-ts-alternative-2}
Let $c,c':(\mathbb{C}^d)^{\otimes 2}\rightarrow(\mathbb{C}^d)^{\otimes 2}$ be two-qudit gates, and let $c\boxtimes c'$ be their TS product with respect to their canonical block partitions, viewed as a two-qudit gate on $(\mathbb{C}^{d^2})^{\otimes 2}$.
\begin{enumerate}[(i)]
\item If either $c$ or $c'$ is entangling, then $c\boxtimes c'$ is entangling.
\item If both $c$ and $c'$ are primitive gates of the same kind, then $c\boxtimes c'$ is also primitive of the same kind.
\end{enumerate}
\end{thm}
\noindent Before investigating the corresponding properties for cabling, we recall some basic properties.
\begin{lem}\label{lem-inverse-of-primitive-also-primitive}
Let $c$ be a two-qudit gate on $(\mathbb{C}^d)^{\otimes 2}$, let $P$ be the flip operator, and let $F,G$ be one-qudit gates on $\mathbb{C}^d$. Then:
\begin{enumerate}[(i)]
\item $P=K_{dd}$, that is, $P$ is the permutation matrix corresponding to the rule $(i-1)d+j\leftrightarrow(j-1)d+i$, for $1\leq i,j\leq d$.
\item $P(G\otimes F)=(F\otimes G)P$.
\item If $c$ is primitive, then $c^{-1}$ is primitive of the same kind.
\item If $c$ is primitive and $|\varphi\rangle$ is an entangled state, then $c|\varphi\rangle$ is also entangled.
\end{enumerate}
\end{lem}

\begin{proof}
$(i)$ follows directly from the definition of $K_{dd}$, and $(ii)$ from the properties of the $\otimes$ product.

$(iii)$ If $c=F\otimes G$, then $c^{-1}=F^{-1}\otimes G^{-1}$. If $c=(F\otimes G)P$, then, by $(ii)$, $c^{-1}=(G^{-1}\otimes F^{-1})P$. In both cases, $c^{-1}$ is primitive of the same kind. $(iv)$ follows from $(iii)$, since otherwise applying $c^{-1}$ to the decomposable state $c|\varphi\rangle$ would imply that $|\varphi\rangle$ is decomposable.
\end{proof}

\begin{figure}[H]
	\begin{columns}
		\begin{column}{.5\textwidth}
				\scalebox{0.99}[0.9]{	$	\Qcircuit @C=0.25cm @R=.25cm {
					& \text{\tiny $q_1$} & &&\qw  & \qw & \qw\\
					& \text{\tiny $q_2$} & && \qw  &\multigate{1}{c}& \qw \\
					& \text{\tiny $q_3$} & && \qw & \ghost{c}& \qw   \\
					& \text{\tiny $q_4$} & && \qw  & \qw & \qw \\
				}$	}
			\scalebox{0.8}[0.9]{	$	\Qcircuit @C=0.25cm @R=.25cm {
				& \text{\tiny $q_1$} & &	&\qw  & \qw & \qw & \qw&\qw & \qw & \qw & \qw &\multigate{1}{c}& \qw& \qw & \qw \\
				& \text{\tiny $q_2$} & && \qw & \qw &\multigate{1}{c}& \qw & \qw & \qw & \qw & \qw & \ghost{c} &\qw &\qw&\qw\\
				& \text{\tiny $q_3$} & && \qw & \qw & \ghost{c}& \qw & \qw& \qw & \qw & \qw &\multigate{1}{c}  & \qw & \qw              & \qw  \\
				& \text{\tiny $q_4$} & &	& \qw & \qw & \qw & \qw&\qw& \qw & \qw & \qw &\ghost{c} & \qw& \qw    & \qw  \\
			}$	}
			\end{column}
		\begin{column}{.6\textwidth}
			$	\Qcircuit @C=0.2cm @R=.2cm {
				& \text{\tiny $q_1$} & && \qw &\qw & \qw \\
				& \text{\tiny $q_2$} & && \qw &\qw & \qw  \\
				& \text{\tiny $q_3$} & && \qw &  \multigate{1}{c}& \qw \\
				& \text{\tiny $q_4$} & && \qw & \ghost{c} & \qw  \\
				& \text{\tiny $q_5$} & && \qw & \qw & \qw  \\
				& \text{\tiny $q_6$} & && \qw & \qw & \qw  \\
			}$\hspace*{10pt}
			\scalebox{0.8}[0.9]{
			$\Qcircuit @C=0.2cm @R=.2cm {
				& \text{\tiny $q_1$} & && \qw &\qw & \qw & \qw & \qw & \qw&\qw & \qw & \qw & \qw &\multigate{1}{c}& \qw& \qw & \qw & \qw & \qw & \qw & \qw & \qw\\
				& \text{\tiny $q_2$} & && \qw & \qw & \qw& \qw &\multigate{1}{c}& \qw & \qw & \qw & \qw & \qw & \ghost{c} &\qw &\qw&\qw& \qw& \multigate{1}{c} & \qw & \qw & \qw & \qw  \\
				& \text{\tiny $q_3$} & && \qw & \multigate{1}{c} & \qw& \qw & \ghost{c}& \qw & \qw& \qw & \qw & \qw &\multigate{1}{c}  & \qw & \qw              & \qw& \qw &\ghost{c}& \qw & \qw  & \qw& \qw\\
				& \text{\tiny $q_4$} & && \qw & \ghost{c} & \qw & \qw & \multigate{1}{c}& \qw&\qw& \qw & \qw & \qw &\ghost{c} & \qw& \qw    & \qw & \qw & \multigate{1}{c} & \qw   & \qw& \qw& \qw \\
				& \text{\tiny $q_5$} & && \qw & \qw & \qw& \qw & \ghost{c}& \qw & \qw& \qw & \qw & \qw &\multigate{1}{c}  & \qw & \qw              & \qw& \qw &\ghost{c}& \qw & \qw & \qw & \qw   \\
				& \text{\tiny $q_6$} & && \qw & \qw & \qw & \qw&\qw& \qw & \qw & \qw & \qw & \qw &\ghost{c} & \qw& \qw    & \qw & \qw & \qw& \qw   & \qw &  \qw& \qw \\
			}$ }
		\end{column}
		\caption{Representing circuits of $c_2$ and $c_2^{-1}c^{(2)}$ (left), and of $c_3$ and $c_3^{-1}c^{(3)}$ (right).}
		\label{fig-circuit-cabling-without-last-gate}
	\end{columns}
\end{figure}
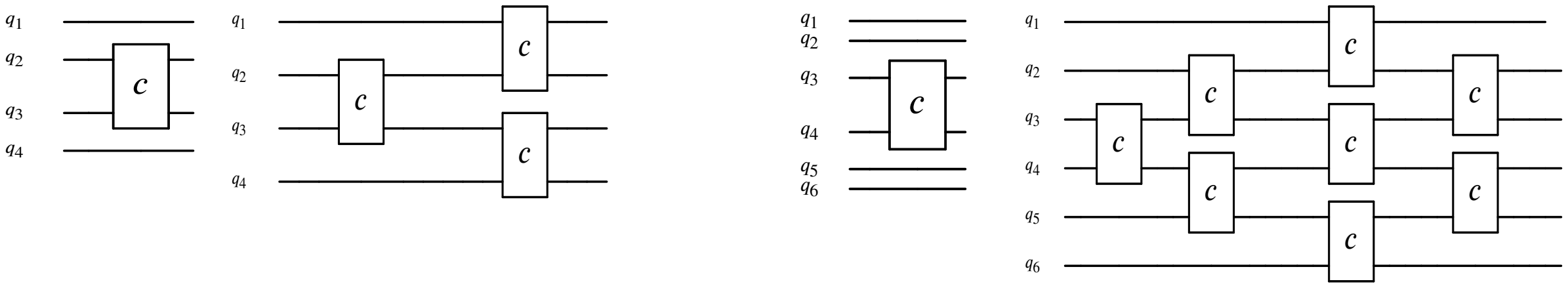

The following lemma highlights the particular role of the gate $c_f$ in the representing circuit of $c^{(f)}$, as it is the only type of elementary gate acting across the two factors of $W\otimes W$. The circuits of $c_f$ and $c_f^{-1}c^{(f)}$ are illustrated for $f=2,3$ in Figure~\ref{fig-circuit-cabling-without-last-gate}.
\vspace{-10pt}
\begin{lem}\label{lem-middle-primitive}
Let $c:(\mathbb{C}^d)^{\otimes 2}\rightarrow(\mathbb{C}^d)^{\otimes 2}$ be an entangling two-qudit gate and let $f\geq 2$. Set $W=(\mathbb{C}^d)^{\otimes f}$. With respect to the decomposition $W\otimes W$, the following assertions hold:
\begin{enumerate}[(i)]
\item The gate $c_f$ is entangling, whereas each gate $c_i$, for $i\neq f$, is primitive.
\item Any product of the gates $c_i$ and their inverses, with $i\neq f$, is primitive.
\end{enumerate}
\end{lem}

\begin{proof}
For $f=2$, the following figure illustrates the gates $c_2$ and $c_1c_3$:

	
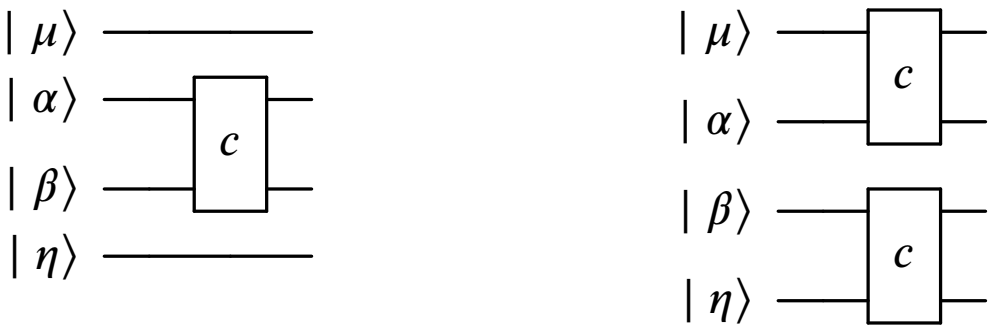
\begin{figure}[H]
		\centering
		\scalebox{0.85}{
			$\Qcircuit @C=0.35cm @R=0.35cm {
				\lstick{\mid\mu\rangle}
				& \qw & \qw & \qw \\
				\lstick{\mid\alpha\rangle}
				& \qw & \multigate{1}{c} & \qw \\
				\lstick{\mid\beta\rangle}
				& \qw & \ghost{c} & \qw \\
				\lstick{\mid\eta\rangle}
				& \qw & \qw & \qw
			}$}
		\hspace{80pt}
		\scalebox{0.85}{
			$\Qcircuit @C=0.35cm @R=0.35cm {
				\lstick{\mid\mu\rangle}
				& \qw & \multigate{1}{c} & \qw \\
				\lstick{\mid\alpha\rangle}
				& \qw & \ghost{c} & \qw \\
				\lstick{\mid\beta\rangle}
				& \qw & \multigate{1}{c} & \qw \\
				\lstick{\mid\eta\rangle}
				& \qw & \ghost{c} & \qw
			}$}
		\label{fig-middle-primitive}
	\end{figure}
$(i)$ Since $c$ is entangling, there exist $|\alpha\rangle,|\beta\rangle\in\mathbb{C}^d$ such that $c(|\alpha\rangle\otimes|\beta\rangle)$ is entangled. Let $|\mu\rangle,|\eta\rangle\in(\mathbb{C}^d)^{\otimes(f-1)}$ be nonzero vectors. The decomposable vector $(|\mu\rangle\otimes|\alpha\rangle)\otimes(|\beta\rangle\otimes|\eta\rangle)$ is mapped by $c_f$ to $|\mu\rangle\otimes c(|\alpha\rangle\otimes|\beta\rangle)\otimes|\eta\rangle$, which is not decomposable in $W\otimes W$. Hence, $c_f$ is entangling. For $i<f$ (resp. $i>f$), the gate $c_i$ acts only on the first (resp. second) factor of $W\otimes W$. Thus, it is of the form $F\otimes Id_W$ (resp. $Id_W\otimes G$), with $F,G$ gates on $W$, and is therefore primitive. $(ii)$ follows from $(i)$ and the fact that the primitive gates on $W\otimes W$ form a subgroup of the unitary group on $W\otimes W$.
\end{proof}
We show that cabling preserves primitiveness and give a condition for the preservation of entanglement.
\begin{thm}\label{thm-cabling-quantum}
Let $c$ be a two-qudit gate, let $f\geq 2$ and set $W=V^{\otimes f}$. With respect to the decomposition $W\otimes W$, the following assertions hold:
\begin{enumerate}[(i)]
\item If $c$ is primitive, then $c^{(f)}$ is primitive of the same kind.
\item Assume that $c$ is an entangling two-qudit gate and let $|\alpha\rangle,|\beta\rangle\in V$ be such that $c(|\alpha\rangle\otimes|\beta\rangle)$ is entangled. If there exist nonzero vectors $|\mu\rangle,|\eta\rangle\in V^{\otimes(f-1)}$ such that
$$(D):\;\;\; (c_f^{-1}c^{(f)})^{-1}(|\mu\rangle\otimes|\alpha\rangle\otimes|\beta\rangle\otimes|\eta\rangle)$$
is decomposable in $W\otimes W$, then $c^{(f)}$ is entangling.
\end{enumerate}
\end{thm}

\begin{proof}
$(i)$ We show that if $c$ is primitive, then $c^{(f)}$ is primitive of the same kind. Assume first that $c=F\otimes G$. Then each gate $c_i$ in the representing circuit of $c^{(f)}$ is a tensor product of single-qudit gates, and is therefore primitive of the first kind with respect to the decomposition $W\otimes W$. Hence, so is $c^{(f)}$.\\
Next, assume that $c=(F\otimes G)P$, or equivalently $c=P(G\otimes F)$. For $f=2$ and $f=3$, the representing circuits of $c^{(f)}$ are illustrated in Figure~\ref{fig-circuit-cabling-primitive}.

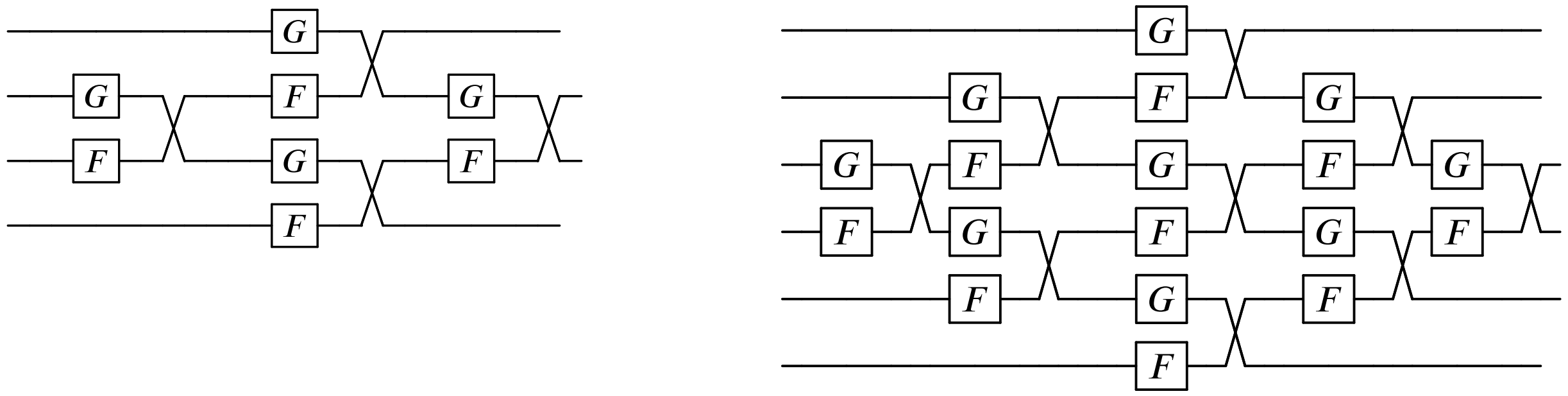
\begin{figure}[H]
	\begin{columns}
		\begin{column}{.4\textwidth}
			\scalebox{0.9}[0.9]{	$	\Qcircuit @C=0.25cm @R=.25cm {
					& \qw & \qw & \qw & \qw&\qw & \qw & \qw & \qw & \qw &\gate{G}& \qw& \qw\link{1}{1} & \link{1}{-1} & \qw & \qw & \qw & \qw & \qw  & \qw\\
					& \qw& \qw &\gate{G}& \qw & \qw\link{1}{1} & \link{1}{-1} & \qw & \qw & \qw & \gate{F} &\qw &\qw\link{-1}{1} & \link{-1}{-1}&\qw& \qw& \gate{G} & \qw & \qw\link{1}{1} & \link{1}{-1} & \qw  \\
					& \qw& \qw & \gate{F}& \qw &\qw\link{-1}{1} & \link{-1}{-1}& \qw & \qw & \qw &\gate{G}  & \qw & \qw\link{1}{1} & \link{1}{-1}             & \qw& \qw &\gate{F}& \qw & \qw\link{-1}{1} & \link{-1}{-1} & \qw    \\
					& \qw & \qw & \qw & \qw&\qw& \qw & \qw & \qw & \qw &\gate{F} & \qw& \qw\link{-1}{1} & \link{-1}{-1}   & \qw & \qw & \qw& \qw   & \qw & \qw \\
				}$	}
		\end{column}
		\hspace{40pt}
		\begin{column}{.4\textwidth}
			$	\Qcircuit @C=0.2cm @R=.2cm {
				& \qw &\qw & \qw & \qw & \qw & \qw&\qw & \qw & \qw & \qw &  \qw&\qw&\gate{G}& \qw& \qw\link{1}{1} & \link{1}{-1} & \qw & \qw & \qw & \qw & \qw & \qw & \qw& \qw& \qw& \qw\\
				& \qw & \qw & \qw& \qw & \qw&\gate{G}& \qw & \qw\link{1}{1} & \link{1}{-1} & \qw & \qw & \qw & \gate{F} &\qw &\qw\link{-1}{1} & \link{-1}{-1}&\qw& \qw& \gate{G} & \qw & \qw\link{1}{1} & \link{1}{-1} & \qw & \qw  & \qw& \qw\\
				& \qw & \gate{G} & \qw& \qw\link{1}{1} & \link{1}{-1} & \gate{F}& \qw & \qw\link{-1}{1} & \link{-1}{-1}& \qw & \qw & \qw &\gate{G}  & \qw & \qw\link{1}{1} & \link{1}{-1}             & \qw& \qw &\gate{F}& \qw & \qw\link{-1}{1} & \link{-1}{-1} & \gate{G} & \qw & \qw\link{1}{1} & \link{1}{-1} & \qw\\
				& \qw & \gate{F} & \qw & \qw\link{-1}{1} & \link{-1}{-1} & \gate{G}& \qw& \qw\link{1}{1} & \link{1}{-1} & \qw & \qw & \qw &\gate{F}& \qw& \qw\link{-1}{1} & \link{-1}{-1}   & \qw & \qw & \gate{G} & \qw   & \qw\link{1}{1} & \link{1}{-1} &  \gate{F}& \qw & \qw\link{-1}{1} & \link{-1}{-1}& \qw\\
				& \qw & \qw & \qw& \qw & \qw& \gate{F}& \qw & \qw\link{-1}{1} & \link{-1}{-1}& \qw & \qw & \qw &\gate{G}  & \qw & \qw\link{1}{1} & \link{1}{-1}              & \qw& \qw &\gate{F}& \qw & \qw\link{-1}{1} & \link{-1}{-1} & \qw & \qw & \qw & \qw& \qw \\
				& \qw & \qw & \qw & \qw & \qw & \qw&\qw& \qw & \qw & \qw& \qw& \qw&\gate{F} & \qw& \qw\link{-1}{1} & \link{-1}{-1}   & \qw & \qw & \qw& \qw   & \qw &  \qw& \qw & \qw& \qw& \qw\\
			}$
		\end{column}
		\caption{Representing circuits of $c^{(2)}$ (left) and $c^{(3)}$ (right), with $c=P(G\otimes F)$.}
		\label{fig-circuit-cabling-primitive}
	\end{columns}
\end{figure}
As illustrated in Figure~\ref{fig-circuit-cabling-primitive}, each of the first $f$ qudits crosses each of the last $f$ qudits exactly once. Thus, each of the first $f$ qudits undergoes $f$ applications of $G$ and is moved to the second block, whereas each of the last $f$ qudits undergoes $f$ applications of $F$ and is moved to the first block. Hence,
$$c^{(f)}=Q\left((G^f)^{\otimes f}\otimes(F^f)^{\otimes f}\right)=\left((F^f)^{\otimes f}\otimes(G^f)^{\otimes f}\right)Q,$$
where $Q=K_{d^f,d^f}$ is the flip operator on $W\otimes W$. Thus, $c^{(f)}$ is primitive of the second kind.

$(ii)$ Set $D=c_f^{-1}c^{(f)}$ and $|\varphi\rangle=|\mu\rangle\otimes|\alpha\rangle\otimes|\beta\rangle\otimes|\eta\rangle$. The following figure illustrates the positions of $|\varphi\rangle$ and $D$ in the representing circuits of $c^{(2)}$ and $c^{(3)}$.

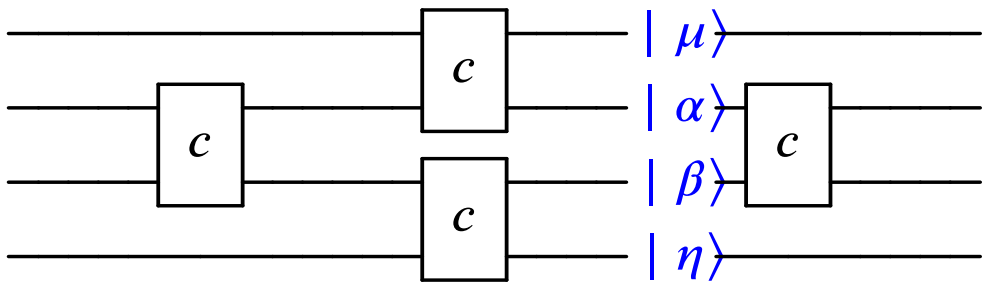
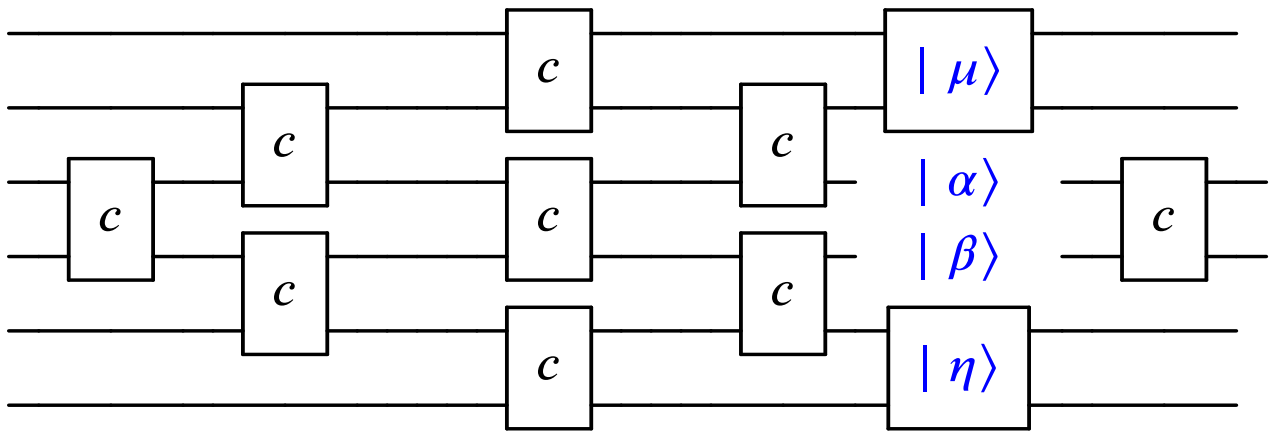
\begin{figure}[H]
\begin{columns}
	\begin{column}{.4\textwidth}
		\scalebox{0.99}[0.9]{	$	\Qcircuit @C=0.2cm @R=.2cm {
				& \qw &\qw & \qw & \qw & \qw & \qw&\qw & \qw & \qw & \qw &\multigate{1}{c}& \qw& \qw & \qw & \qw &&\textcolor{blue}{\mid \mu \rangle}&& \qw & \qw & \qw & \qw & \qw& \qw\\
				& \qw & \qw & \qw& \qw &\multigate{1}{c}& \qw & \qw & \qw & \qw & \qw & \ghost{c} &\qw &\qw&\qw& \qw&&	\textcolor{blue}{\mid \alpha \rangle}&& \multigate{1}{c} & \qw & \qw & \qw & \qw& \qw  \\
				& \qw & \qw & \qw& \qw & \ghost{c}& \qw & \qw& \qw & \qw & \qw &\multigate{1}{c}  & \qw & \qw              & \qw& \qw&&\textcolor{blue}{	\mid \beta \rangle}& &\ghost{c}& \qw & \qw & \qw & \qw & \qw  \\
				& \qw & \qw & \qw & \qw& \qw & \qw&\qw& \qw & \qw & \qw &\ghost{c} & \qw& \qw    & \qw & \qw &&	\textcolor{blue}{\mid \eta \rangle}&& \qw& \qw   & \qw &  \qw& \qw & \qw\\
			}$	}\\
	\end{column}
	\hspace{40pt}
	\begin{column}{.4\textwidth}
		\scalebox{0.99}[0.9]{$	\Qcircuit @C=0.2cm @R=.2cm {
				& \qw &\qw & \qw & \qw & \qw & \qw&\qw & \qw & \qw & \qw &\multigate{1}{c}& \qw& \qw & \qw & \qw & \qw & \qw &	\multigate{1}{\textcolor{blue}{\mid \mu \rangle}}& \qw & \qw & \qw& \qw\\
				& \qw & \qw & \qw& \qw &\multigate{1}{c}& \qw & \qw & \qw & \qw & \qw & \ghost{c} &\qw &\qw&\qw& \qw& \multigate{1}{c} & \qw&	\ghost{\mid \mu \rangle}&  \qw & \qw & \qw& \qw  \\
				& \qw & \multigate{1}{c} & \qw& \qw & \ghost{c}& \qw & \qw& \qw & \qw & \qw &\multigate{1}{c}  & \qw & \qw              & \qw& \qw &\ghost{c}& \qw  &	\textcolor{blue}{\mid \alpha \rangle} &&\qw& \multigate{1}{c} & \qw & \qw  \\
				& \qw & \ghost{c} & \qw & \qw & \multigate{1}{c}& \qw&\qw& \qw & \qw & \qw &\ghost{c} & \qw& \qw    & \qw & \qw & \multigate{1}{c}    & \qw & 	\textcolor{blue}{\mid \beta \rangle}&&\qw& \ghost{c}& \qw & \qw\\
				& \qw & \qw & \qw& \qw & \ghost{c}& \qw & \qw& \qw & \qw & \qw &\multigate{1}{c}  & \qw & \qw              & \qw& \qw &\ghost{c}& \qw&\multigate{1}{\textcolor{blue}{\mid \eta \rangle}} & \qw & \qw & \qw & \qw  \\
				& \qw & \qw & \qw & \qw& \qw & \qw&\qw& \qw & \qw & \qw &\ghost{c} & \qw& \qw    & \qw & \qw & \qw&\qw &  \ghost{\mid \eta\rangle}  & \qw &  \qw& \qw & \qw\\
			}$}
	\end{column}
\end{columns}
\end{figure}
\vspace{-18pt}
By Lemma~\ref{lem-middle-primitive}$(i)$ and its proof, $c_f|\varphi\rangle$ is entangled, whereas by assumption $(D)$, $D^{-1}|\varphi\rangle$ is decomposable in $W\otimes W$. Since $c^{(f)}D^{-1}|\varphi\rangle=c_f|\varphi\rangle$, the gate $c^{(f)}$ is entangling.
\end{proof}
We illustrate Theorem~\ref{thm-cabling-quantum} with two entangling two-qubit gates, a YBE gate and the CNOT gate, whose $2$-cablings are also entangling. Let $R$ be the entangling YBE gate from Example~\ref{ex1-kaufman}. For the decomposable state $|\varphi\rangle=|0000\rangle$, we obtain 
$R^{(2)}|\varphi\rangle=\frac{1}{2}(|1001\rangle-|0011\rangle-|0110\rangle-|1100\rangle),$
which is not decomposable in $W\otimes W$. Next, let $c$ be the CNOT gate. Let  $|+\rangle=\frac{1}{\sqrt{2}}(|0\rangle+|1\rangle)$, then  $c(|+\rangle\otimes|0\rangle)=\frac{1}{\sqrt{2}}(|00\rangle+|11\rangle)$, an entangled state in $(\mathbb{C}^2)^{\otimes 2}$. Set $|\varphi\rangle=|+\rangle\otimes|0\rangle\otimes|+\rangle\otimes|0\rangle$, then $c^{(2)}|\varphi\rangle=\frac{1}{2}(|0000\rangle+|0011\rangle+|1110\rangle+|1101\rangle),$ an entangled state in $W\otimes W$. 
\subsection{Cabling and entanglement: the case of diagonal gates}
Despite the preceding examples, classical cabling does not always preserve the entangling property, as we show for diagonal gates. For a diagonal gate $c$, the associated gates $c_i$ commute pairwise. We first show that the 2-cabling of the controlled-$Z$ gate is primitive, although the gate itself is entangling. Note that the controlled-$Z$ gate is not a YBE gate.
\begin{prop}\label{prop:cz}
	The controlled-$Z$ gate $c=\operatorname{CZ}
	=\operatorname{diag}(1,1,1,-1)$ 
	is entangling, whereas its $2$-cabling is primitive. Furthermore, 
	$c^{(2)}=c\otimes c$, where $c^{(2)}: (\mathbb{C}^4)^{\otimes 2} \rightarrow (\mathbb{C}^4)^{\otimes 2}$.
\end{prop}
\begin{proof}
	Set $|+\rangle=(|0\rangle+|1\rangle)/\sqrt2$.
	Then, $c(|+\rangle\otimes|+\rangle)
	=\tfrac12(|00\rangle+|01\rangle+|10\rangle-|11\rangle)$, which is an entangled 2-qubit.  Hence $c$ is entangling. 
	The 2-cabling of $c$ satisfies $c^{(2)}
	=\,c_2c_1c_3c_2=\,c\otimes c$, since $ c_1,c_2,c_3$ are diagonal and commute, and moreover $c$ is involutive. So,  $c^{(2)}$ is a primitive gate on  $\mathbb{C}^4\otimes  \mathbb{C}^4$.
\end{proof}
We now investigate the behavior of diagonal gates
under the cabling operation. In this case, we obtain
a necessary and sufficient condition for the
preservation of the entangling property.
\begin{prop}\label{prop-cabling-diagonal}
	Let $c: (\mathbb{C}^d)^{ \otimes 2}\rightarrow (\mathbb{C}^d)^{ \otimes 2}$  be a diagonal two-qudit gate and let
	$f\geq 2$. Then
	\[
	c^{(f)}=
	\prod_{i=1}^{2f-1}c_i^{\min(i,2f-i)}
	\]
    Moreover, $c^{(f)}$ is primitive with respect to the decomposition $(\mathbb C^d)^{\otimes f}\otimes(\mathbb C^d)^{\otimes f}$ if and only if the ordinary $f$-th power $c^f$ of $c$ is primitive on $(\mathbb C^d)^{\otimes 2}$.
\end{prop}
\begin{proof}
Counting the occurrences of $c_i$ in the representing circuit of $c^{(f)}$, and since the gates $c_i$ commute pairwise, we obtain $c^{(f)}=\prod_{i=1}^{2f-1}c_i^{\min(i,2f-i)}$. In particular, we have
$$c^{(f)}=\underbrace{\left(\prod_{i=1}^{f-1}c_i^i c_{2f-i}^i\right)}_{T}c_f^f$$
Since each gate $c_i$, for $i\neq f$, acts only on one factor of $(\mathbb{C}^d)^{\otimes f}\otimes(\mathbb{C}^d)^{\otimes f}$, it is primitive. Hence, $T$ is primitive. Since the primitive gates form a subgroup, $c^{(f)}$ is primitive if and only if $c_f^f$ is primitive. Now, if $c^f$ is primitive, then, being diagonal, it is primitive of the first kind, and hence so is $c_f^f$. Conversely, if $c^f$ is entangling, then $c_f^f$ is entangling by Lemma~\ref{lem-middle-primitive}, applied to the gate $c^f$.
\end{proof}
Proposition \ref{prop-cabling-diagonal} implies the following for involutive diagonal two-qudit gates: 
  for  $f$ even,  $c^f=1$ and then $c^{(f)}$
		is primitive, and for  $f$ odd, $c^{(f)}=c$
		and then $c^{(f)}$	is entangling if and only if $c$ is entangling.
\section{Virtual braids and the TS product}
In this section, we give a geometric interpretation of the iterated TS product in terms of virtual braids, construct representations of virtual braid groups and introduce a notion of virtual cabling.
\subsection{A braid-theoretic interpretation of the TS product}
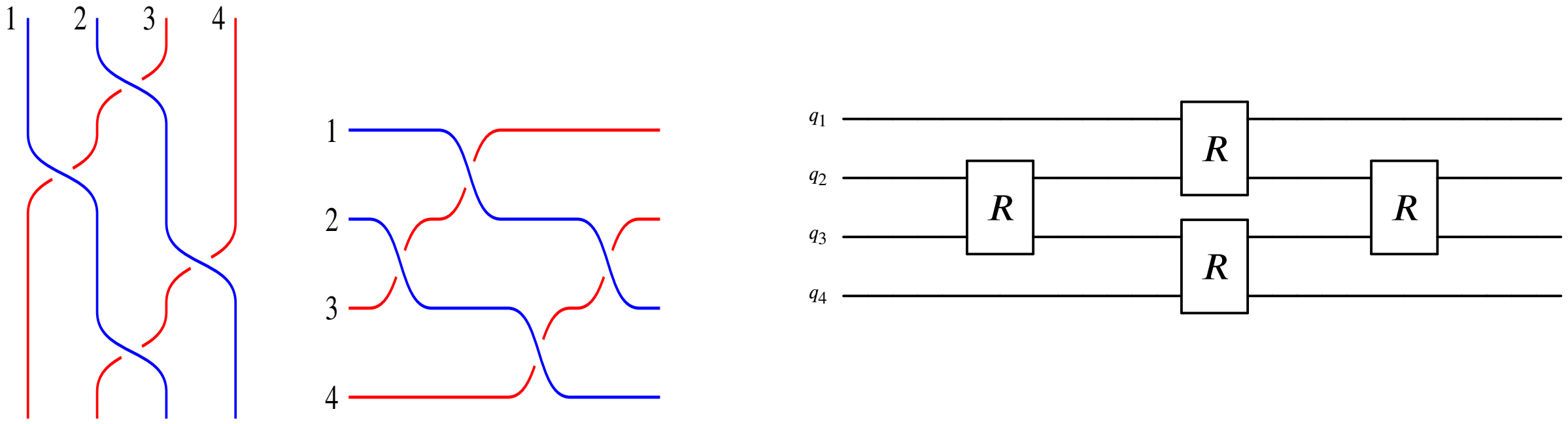
\begin{figure}[H]
	$\vcenter{\hbox{%
	\scalebox{0.7}[0.9]{	\begin{tikzpicture}
		\braid[line width=1pt, number of strands=4,
		style strands={1}{blue},
		style strands={2}{blue},style strands={3}{red},style strands={4}{red}] (braid) a_2 a_1 a_3a_2;
		\node[left] at (braid-1-s) {1};
		\node[left] at (braid-2-s) {2};
		\node[left] at (braid-3-s) {3};
		\node[left] at (braid-4-s) {4};
		\end{tikzpicture}
		\hspace{30pt}\begin{tikzpicture}
		\braid[rotate=90,line width=1pt, number of strands=4,
		xscale=-1,
		style strands={1}{blue},
		style strands={2}{blue},style strands={3}{red},style strands={4}{red}] (braid) a_2 a_1 a_3 a_2;
		\node[left] at (braid-1-s) {1};
		\node[left] at (braid-2-s) {2};
		\node[left] at (braid-3-s) {3};
		\node[left] at (braid-4-s) {4};
		\end{tikzpicture}} }}$
	\hspace{30pt}
	$\vcenter{\hbox{%
	\Qcircuit @C=0.25cm @R=.25cm {
		& \text{\tiny $q_1$} && \qw &\qw & \qw & \qw & \qw & \qw&\qw & \qw & \qw & \qw &\multigate{1}{R}& \qw& \qw & \qw & \qw & \qw & \qw & \qw & \qw & \qw& \qw\\
		& \text{\tiny $q_2$} && \qw & \qw & \qw& \qw &\multigate{1}{R}& \qw & \qw & \qw & \qw & \qw & \ghost{R} &\qw &\qw&\qw& \qw& \multigate{1}{R} & \qw & \qw & \qw & \qw& \qw  \\
		& \text{\tiny $q_3$} && \qw & \qw & \qw& \qw & \ghost{R}& \qw & \qw& \qw & \qw & \qw &\multigate{1}{R}  & \qw & \qw              & \qw& \qw &\ghost{R}& \qw & \qw & \qw & \qw & \qw  \\
		& \text{\tiny $q_4$} && \qw & \qw & \qw & \qw & \qw & \qw&\qw& \qw & \qw & \qw &\ghost{R} & \qw& \qw    & \qw & \qw & \qw& \qw   & \qw &  \qw& \qw & \qw\\
		}}}$
	\caption{The cabled braid $\sigma_1^{(2)}$, its diagram after rotation and mirroring, the representing circuit of $R^{(2)}$.}
	\label{fig-cabled-braid-circuit}
\end{figure}

The representing circuit of $R^{(f)}$ can be obtained from the diagram of the cabled braid $\sigma_1^{(f)}$ by replacing each positive crossing by $R$ and each negative crossing by $R^{-1}$, after rotation and mirroring of the diagram. This correspondence is illustrated for $f=2$ in Figure~\ref{fig-cabled-braid-circuit}.
By Proposition~\ref{prop-ts-cabling-same-circuit}, the representing circuits of $R^{(f)}$ and $\boxtimes^f R$ differ only in their peripheral operators. Interpreting the flip operator $P$ as a virtual crossing and $R$ as a positive classical crossing, we obtain a virtual braid diagram associated with $\boxtimes^f R$, as illustrated for $f=2$:
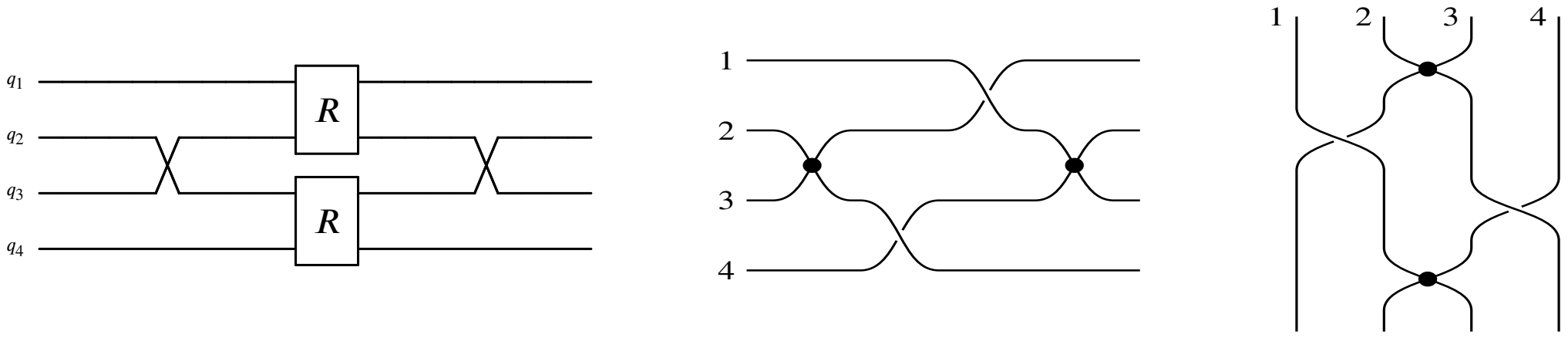
\begin{figure}[H]
	\centering
	$\vcenter{\hbox{
		\scalebox{0.8}[0.8]{	\Qcircuit @C=0.25cm @R=.25cm {
				& \text{\tiny $q_1$} && \qw &\qw & \qw & \qw & \qw & \qw&\qw & \qw & \qw & \qw &\multigate{1}{R}& \qw& \qw & \qw & \qw & \qw & \qw & \qw & \qw & \qw& \qw\\
				& \text{\tiny $q_2$} && \qw & \qw & \qw& \qw &\qw\link{1}{1} & \link{1}{-1} & \qw & \qw & \qw & \qw & \ghost{R} &\qw &\qw&\qw& \qw& \qw\link{1}{1} & \link{1}{-1} & \qw & \qw & \qw & \qw  \\
				& \text{\tiny $q_3$} && \qw & \qw & \qw& \qw &\qw\link{-1}{1} & \link{-1}{-1} & \qw & \qw & \qw & \qw &\multigate{1}{R}  & \qw & \qw              & \qw& \qw &\qw\link{-1}{1} & \link{-1}{-1} & \qw & \qw & \qw & \qw  \\
				& \text{\tiny $q_4$} && \qw & \qw & \qw & \qw & \qw & \qw&\qw& \qw & \qw & \qw &\ghost{R} & \qw& \qw    & \qw & \qw & \qw& \qw   & \qw &  \qw& \qw & \qw\\
			}}}}$
	\hspace{20pt}
	$\vcenter{\hbox{
		\scalebox{0.75}[0.6]{\begin{tikzpicture}
			\pic[rotate=90,local bounding box=my braid,braid/.cd,
			number of strands = 4,
			thick,
			name prefix=braid]
			{braid={ s_2, s_1^{-1},s_3^{-1},s_2}};
			\filldraw (intersection of braid-2-0--braid-2-1 and braid-3-0--braid-3-1)
			circle[red,radius=0.1cm];
			\filldraw (intersection of braid-1-3--braid-1-4 and braid-4-3--braid-4-4)
			circle[red,radius=0.1cm];
			\node[left] at (braid-1-s) {4};
			\node[left] at (braid-2-s) {3};
			\node[left] at (braid-3-s) {2};
			\node[left] at (braid-4-s) {1};
		\end{tikzpicture}}}}$
	\hspace{20pt}
	$\vcenter{\hbox{
		\scalebox{0.75}[0.6]{\begin{tikzpicture}
			\pic[local bounding box=my braid,braid/.cd,
			number of strands = 4,
			thick,
			name prefix=braid]
			{braid={ s_2, s_1,s_3,s_2}};
			\filldraw (intersection of braid-2-0--braid-2-1 and braid-3-0--braid-3-1)
			circle[red,radius=0.1cm];
			\filldraw (intersection of braid-1-3--braid-1-4 and braid-4-3--braid-4-4)
			circle[red,radius=0.1cm];
			\node[left] at (braid-1-s) {1};
			\node[left] at (braid-2-s) {2};
			\node[left] at (braid-3-s) {3};
			\node[left] at (braid-4-s) {4};
		\end{tikzpicture}}}}$
	\caption{The representing circuit of $\boxtimes^2 R$, the associated horizontal virtual braid diagram and the corresponding virtual braid $\tau_2\sigma_1\sigma_3\tau_2$.}
	\label{fig-ex-virtual-braid-Ts}
\end{figure}

\begin{figure}[H]
	\begin{minipage}[b]{0.6\textwidth}
		\scalebox{0.7}[0.9]{	$\Qcircuit @C=0.25cm @R=.25cm {
				& \qw & \qw & \qw & \qw&\qw & \qw & \qw & \qw &\multigate{1}{R}& \qw& \qw & \qw & \qw & \qw & \qw & \qw & \qw & \qw& \qw\\
				& \qw& \qw &\qw\link{1}{1} & \link{1}{-1} & \qw & \qw & \qw & \qw & \ghost{R} &\qw &\qw&\qw& \qw& \qw\link{1}{1} & \link{1}{-1} & \qw & \qw & \qw& \qw  \\
				& \qw& \qw &\qw\link{-1}{1} & \link{-1}{-1} & \qw & \qw & \qw & \qw &\multigate{1}{R}  & \qw & \qw              & \qw& \qw &\qw\link{-1}{1} & \link{-1}{-1} & \qw & \qw & \qw & \qw  \\
				& \qw & \qw & \qw & \qw&\qw& \qw & \qw & \qw &\ghost{R} & \qw& \qw    & \qw & \qw & \qw& \qw   & \qw &  \qw& \qw & \qw
			}$}
		\hspace{-10pt}
		\scalebox{0.7}[0.9]{	$\Qcircuit @C=0.25cm @R=.25cm {
				& \qw & \qw & \qw & \qw&\qw & \qw & \qw & \qw &\multigate{1}{R'}& \qw& \qw & \qw & \qw & \qw & \qw & \qw & \qw & \qw& \qw\\
				& \qw& \qw &\qw\link{1}{1} & \link{1}{-1} & \qw & \qw & \qw & \qw & \ghost{R'} &\qw &\qw&\qw& \qw& \qw\link{1}{1} & \link{1}{-1} & \qw & \qw & \qw& \qw  \\
				& \qw& \qw &\qw\link{-1}{1} & \link{-1}{-1} & \qw & \qw & \qw & \qw &\multigate{1}{R'}  & \qw & \qw              & \qw& \qw &\qw\link{-1}{1} & \link{-1}{-1} & \qw & \qw & \qw & \qw  \\
				& \qw & \qw & \qw & \qw&\qw& \qw & \qw & \qw &\ghost{R'} & \qw& \qw    & \qw & \qw & \qw& \qw   & \qw &  \qw& \qw & \qw\\
			}$}
	\end{minipage}
	\hfill 
	\begin{minipage}[b]{0.4\textwidth}
		\scalebox{0.7}[0.9]{	$\Qcircuit @C=0.25cm @R=.25cm {
				& \qw & \qw & \qw & \qw&\qw & \qw & \qw & \qw &\multigate{1}{R}& \qw& \qw & \qw & \qw & \qw & \qw \\
				& \qw& \qw &\qw\link{1}{1} & \link{1}{-1} & \qw & \qw & \qw & \qw & \ghost{R} &\qw &\qw&\qw& \qw&   \qw& \qw  \\
				& \qw& \qw &\qw\link{-1}{1} & \link{-1}{-1} & \qw & \qw & \qw & \qw &\multigate{1}{R}  & \qw & \qw              & \qw& \qw  & \qw & \qw  \\
				& \qw & \qw & \qw & \qw&\qw& \qw & \qw & \qw &\ghost{R} & \qw& \qw    & \qw & \qw & \qw& \qw  }$}
		\hspace{-10pt}
		\scalebox{0.7}[0.9]{	$\Qcircuit @C=0.25cm @R=.25cm {
				&\qw & \qw & \qw & \qw &\multigate{1}{R'}& \qw& \qw & \qw & \qw & \qw & \qw & \qw & \qw & \qw& \qw\\
				& \qw& \qw & \qw & \qw & \ghost{R'} &\qw &\qw&\qw& \qw& \qw\link{1}{1} & \link{1}{-1} & \qw & \qw & \qw& \qw  \\
				& \qw& \qw & \qw & \qw &\multigate{1}{R'}  & \qw & \qw              & \qw& \qw &\qw\link{-1}{1} & \link{-1}{-1} & \qw & \qw & \qw & \qw  \\
				&\qw& \qw & \qw & \qw &\ghost{R'} & \qw& \qw    & \qw & \qw & \qw& \qw   & \qw &  \qw& \qw & \qw\\
			}$}
	\end{minipage}
	\vspace{5pt}
	\caption{Concatenation of the representing circuits of $\boxtimes^2 R$ and $\boxtimes^2 R'$ (left), and the equivalent circuit obtained after cancellation of $P_2^2$ (right).}
	\label{fig-circuit--concatenation}
\end{figure}
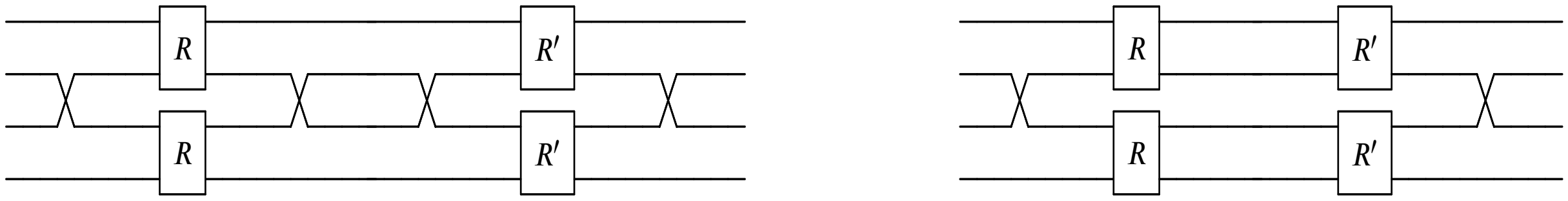

The multiplicative property of the iterated TS product also admits a geometric interpretation. Let $R,R'$ be two $R$-matrices of the same size and let $f\geq 2$. Denote by $S_f$ the product of the peripheral flip operators appearing on the left of $R^{\otimes f}$ in the expression of $\boxtimes^f R$. We then have $\boxtimes^f R=S_f R^{\otimes f}S_f^{-1}$ and $(\boxtimes^f R)(\boxtimes^f R')
=S_f R^{\otimes f}S_f^{-1}S_f(R')^{\otimes f}S_f^{-1}
=S_f(RR')^{\otimes f}S_f^{-1}
=\boxtimes^f(RR').$
In terms of the representing circuits, this amounts to concatenating the two circuits and cancelling the adjacent flip operators, as illustrated for $f=2$ in Figure~\ref{fig-circuit--concatenation}.

\begin{figure}[H]
	\centering
	\begin{minipage}[b]{0.45\textwidth}
		\centering
		\scalebox{0.99}[0.6]{\begin{tikzpicture}
			\pic[local bounding box=my braid,braid/.cd,
			number of strands = 4,
			thick,
			name prefix=braid]
			{braid={ s_2, s_1,s_3,s_2}};
			\filldraw (intersection of braid-2-0--braid-2-1 and braid-3-0--braid-3-1)
			circle[red,radius=0.1cm];
			\node[above,blue, fill=white, inner sep=0.5pt, font=\small] at (intersection of braid-1-1--braid-1-2 and braid-3-1--braid-3-2) {$R$};
			\node[above,blue, fill=white, inner sep=0.5pt, font=\small] at (intersection of braid-2-2--braid-2-3 and braid-4-2--braid-4-3) {$R$};
			\filldraw (intersection of braid-1-3--braid-1-4 and braid-4-3--braid-4-4)
			circle[red,radius=0.1cm];
			\end{tikzpicture}}\\
		\vspace{-5pt}
		\scalebox{0.99}[0.6]{\begin{tikzpicture}
			\pic[local bounding box=my braid,braid/.cd,
			number of strands = 4,
			thick,name prefix=braid]
			{braid={ s_2, s_1,s_3,s_2}};
			\filldraw (intersection of braid-2-0--braid-2-1 and braid-3-0--braid-3-1)
			circle[red,radius=0.1cm];
			\node[above,blue, fill=white, inner sep=0.5pt, font=\small] at (intersection of braid-1-1--braid-1-2 and braid-3-1--braid-3-2) {$R'$};
			\node[above,blue, fill=white, inner sep=0.5pt, font=\small] at (intersection of braid-2-2--braid-2-3 and braid-4-2--braid-4-3) {$R'$};
			\filldraw (intersection of braid-1-3--braid-1-4 and braid-4-3--braid-4-4)
			circle[red,radius=0.1cm];
			\end{tikzpicture}}
	\end{minipage}
	\hfill $\rightwavearrow$
	\begin{minipage}[b]{0.45\textwidth}
		\centering 
		\scalebox{0.99}[0.6]{\begin{tikzpicture}
			\pic[local bounding box=my braid,braid/.cd,
			number of strands = 4,
			thick,
			name prefix=braid]
			{braid={ s_2, s_1,s_3}};
			\filldraw (intersection of braid-2-0--braid-2-1 and braid-3-0--braid-3-1)
			circle[red,radius=0.1cm];
			\node[above,blue, fill=white, inner sep=0.5pt, font=\small] at (intersection of braid-1-1--braid-1-2 and braid-3-1--braid-3-2) {$R$};
			\node[above,blue, fill=white, inner sep=0.5pt, font=\small] at (intersection of braid-2-2--braid-2-3 and braid-4-2--braid-4-3) {$R$};
			\end{tikzpicture}}\\
		\vspace{-5pt}
		\scalebox{0.99}[0.6]{\begin{tikzpicture}
			\pic[local bounding box=my braid,braid/.cd,
			number of strands = 4,
			thick,
			name prefix=braid]
			{braid={ s_1,s_3,s_2}};
			\node[above,blue, fill=white, inner sep=0.5pt, font=\small] at (intersection of braid-1-0--braid-1-1 and braid-2-0--braid-2-1) {$R'$};
			\node[above,blue, fill=white, inner sep=0.5pt, font=\small] at (intersection of braid-3-1--braid-3-2 and braid-4-1--braid-4-2) {$R'$};
			\filldraw (intersection of braid-1-2--braid-1-3 and braid-4-2--braid-4-3)
			circle[red,radius=0.1cm];
			\end{tikzpicture}}
	\end{minipage}
	\vspace{10pt}
	\caption{Concatenation of the labelled virtual braid diagrams associated with $\boxtimes^2 R$ and $\boxtimes^2 R'$ (left), and the equivalent diagram obtained after cancellation of $\tau_2^2$ (right).}
	\label{fig-virtual-label-R-concatenation}
\end{figure}
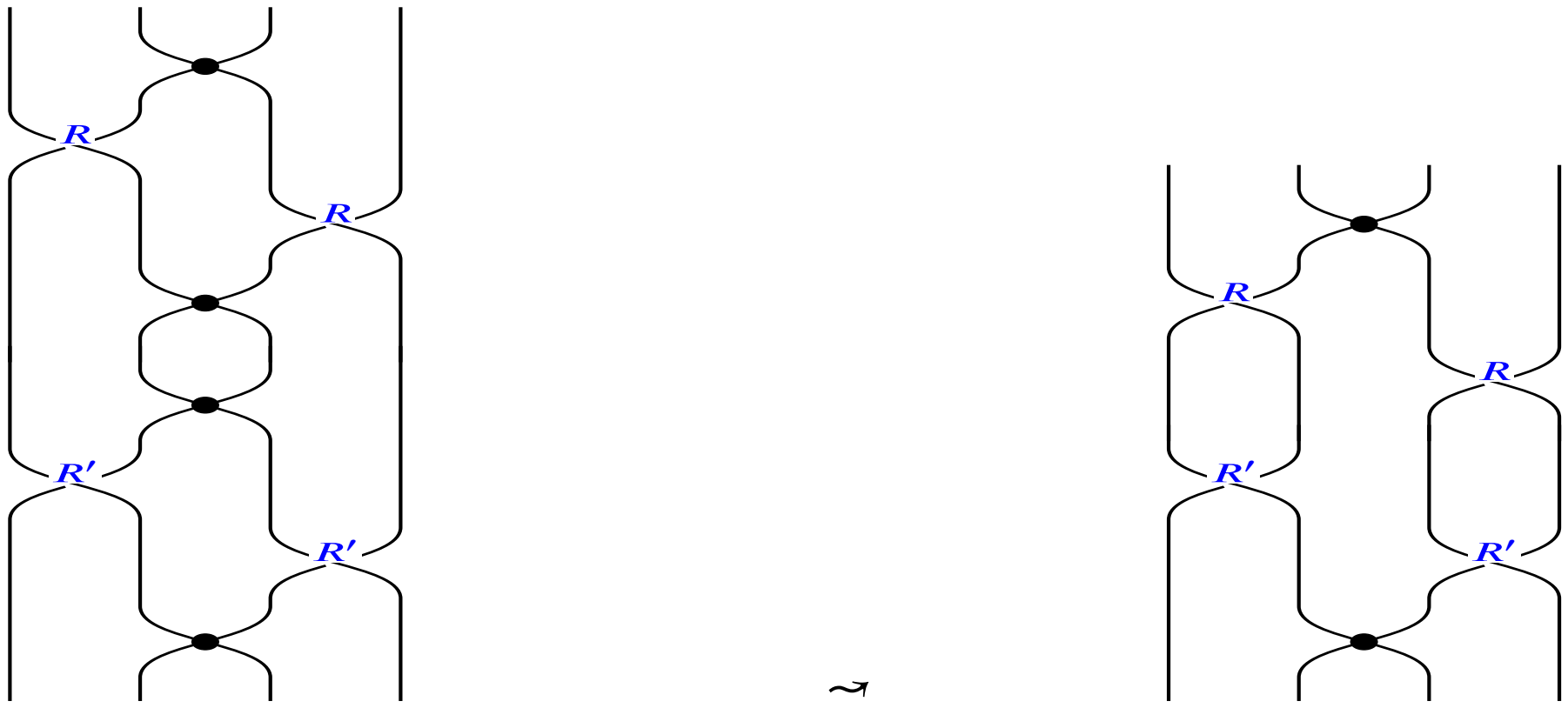

To describe this property in terms of virtual braids, we label the classical crossings by their corresponding $R$-matrices. The cancellation of the flip operators then corresponds to the cancellation of pairs of virtual crossings, as illustrated in Figure~\ref{fig-virtual-label-R-concatenation}.

Thus, the multiplicative property of the iterated TS product is reflected geometrically in the concatenation of labelled virtual braid diagrams. Note that the resulting diagram corresponds to $\boxtimes^f(RR')$, although the product $RR'$ is not necessarily an $R$-matrix.

\subsection{Representations of virtual braid groups}

The geometric interpretation described above suggests extending the classical braid group representations associated with $R$ to virtual braid groups, by assigning the flip operator $P$ to virtual crossings.

\begin{thm}\label{thm-1-1-correspondence-ts-virtual}
Let $V$ be a finite-dimensional vector space over a field $\mathbb{F}$ (or a module over a commutative ring $\mathbb{F}$), and let $R$ be an $R$-matrix on $V\otimes V$. Then, for every $n\geq 2$, there exists a group homomorphism
\begin{gather}\label{eqn-rho-RP}
\rho_n^{R,P}:VB_n\longrightarrow GL(V^{\otimes n})\\
\sigma_j\longmapsto R_j=Id_V^{\otimes(j-1)}\otimes R\otimes Id_V^{\otimes(n-j-1)}\nonumber\\
\tau_j\longmapsto P_j=Id_V^{\otimes(j-1)}\otimes P\otimes Id_V^{\otimes(n-j-1)}\nonumber
\end{gather}
 where $1\leq j\leq n-1$.
\end{thm}
\begin{proof}
It suffices to verify that the images of the generators of $VB_n$ satisfy the defining relations in (\ref{eqn-pres-vbn}). The braid relations follow from the YBE, and the symmetric group relations follow from the fact that the operators $P_i$ act as adjacent transpositions on the tensor factors. Moreover, $R_iP_j=P_jR_i$ whenever $|i-j|\geq 2$, since these operators act on disjoint tensor factors. It remains to verify the mixed relation $P_iP_{i+1}R_i=R_{i+1}P_iP_{i+1}$, or equivalently,  $P_iP_{i+1}R_iP_{i+1}P_i=R_{i+1}$:
\begin{figure}[H]
	\centering
	$\vcenter{\hbox{
			\Qcircuit @C=0.25cm @R=.25cm {
				\text{\tiny $i$}	& &&\qw & \qw & \qw& \qw &\qw\link{1}{1} & \link{1}{-1} & \qw & \qw & \qw & \qw & \qw &\qw &\qw&\qw& \qw& \multigate{1}{R} & \qw & \qw & \qw & \qw & \qw &\qw&\qw&\qw &\qw &\qw\link{1}{1} & \link{1}{-1}&\qw&\qw\\
				\text{\tiny $i+1$}&&& \qw & \qw & \qw& \qw &\qw\link{-1}{1} & \link{-1}{-1} & \qw & \qw & \qw &\qw\link{1}{1} & \link{1}{-1}  & \qw & \qw              & \qw& \qw &\ghost{R}&  \qw & \qw & \qw & \qw &\qw\link{1}{1} & \link{1}{-1} &\qw &\qw &\qw &\qw\link{-1}{1} & \link{-1}{-1} & \qw& \qw\\
				\text{\tiny $i+2$}&&& \qw & \qw & \qw & \qw & \qw & \qw&\qw& \qw & \qw  &\qw\link{-1}{1} & \link{-1}{-1} & \qw& \qw    & \qw & \qw & \qw& \qw   & \qw &  \qw& \qw& \qw\link{-1}{1} & \link{-1}{-1} & \qw & \qw & \qw & \qw & \qw & \qw & \qw\\
	}}}$\hspace{50pt}
	$\vcenter{\hbox{
		\Qcircuit @C=0.25cm @R=.25cm {
			\text{\tiny $i$}	& &&\qw & \qw & \qw& \qw  & \qw & \qw & \qw & \qw &\qw &\qw&\qw& \qw   \\
			\text{\tiny $i+1$}&&& \qw & \qw & \qw& \qw & \multigate{1}{R} & \qw & \qw              & \qw& \qw &  \qw & \qw  \\
			\text{\tiny $i+2$}&&& \qw & \qw & \qw & \qw  & \ghost{R} & \qw &\qw& \qw & \qw & \qw  &\qw& \qw    \\
	}}}$
	\caption{Representing circuits of $Q= \,P_iP_{i+1}R_iP_{i+1}P_i$ (left) and $R_{i+1}$ (right).}
	\label{fig-mixed-relation}
\end{figure}
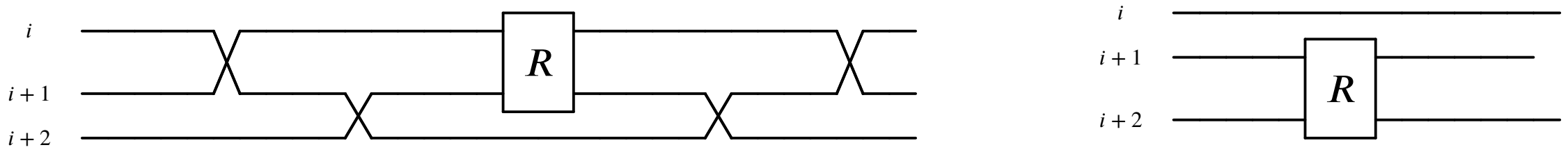
\noindent As illustrated in Figure~\ref{fig-mixed-relation}, $Q$ sends $i$ to itself and applies $R$ to the tensor factors $(i+1)$-st and $(i+2)$-nd, that is $Q=R_{i+1}$. Thus, $\rho_n^{R,P}$ defines a representation of $VB_n$.
\end{proof}
\begin{rem}
For $n\geq 3$, $\rho_n^{R,P}$ factors through the welded braid group $WB_n$ if and only if $R_iR_{i+1}P_i=P_{i+1}R_iR_{i+1}$ for every $1\leq i\leq n-2$. This relation is satisfied when $R=P$, but not by every $R$-matrix.
\end{rem}
\subsection{Virtual cabling and virtually cabled representations}
Cabling operations for virtual braids have been studied by Bardakov, Mikhailov and Wu \cite{bardakov-mikhailov-wu} and by Bardakov and Wu \cite{bardakov-wu} in connection with the structure of virtual pure braid groups. Our construction arises from a different perspective, namely the geometric interpretation of the iterated TS product of $R$-matrices. It consists in rearranging several copies of a virtual braid by means of virtual crossings. This leads us to introduce the following notion of virtual cabling. Let $f\geq 2$. Given $v\in VB_n$, we denote by $v^{\oplus f}\in VB_{nf}$ the virtual braid obtained by placing $f$ copies of $v$ side by side, each on $n$ consecutive strands. We then define the virtual $f$-cabling of $v$, denoted by $\Psi_f(v)\in VB_{nf}$, by suitably rearranging the strands at both ends of $v^{\oplus f}$ using only virtual crossings, as illustrated in Figure \ref{fig-virtual-cabling} (see Fig. \ref{fig-ex-virtual-braid} to compare with the classical cabling of $\sigma_1$):
\begin{figure}[H]
	\centering
	\scalebox{0.75}[0.6]{
		\begin{tikzpicture}
		\braid[line width=1pt,
		nudge factor=-0.25,
		control factor=0.75,
		number of strands=2,
		style strands={1}{blue},
		style strands={2}{red}
		] (braid1) at (0,0) s_1;
		
		\foreach \i in {1,...,2}{
			\node[left,font=\small]
			at (braid1-\i-s) {\i};
		}
		\end{tikzpicture}}
\hspace{10pt}
	$\xrightarrow{\Psi_2}$
\hspace{10pt}
  \scalebox{0.75}[0.6]{
\begin{tikzpicture}
    \tikzset{
        braid/strand 1/.style={draw=blue},
        braid/strand 2/.style={draw=blue},
        braid/strand 3/.style={draw=red},
        braid/strand 4/.style={draw=red}
    }
    \pic[local bounding box=my braid,braid/.cd,
    number of strands=4,
    thick,
    name prefix=braid]
    {braid={s_2,s_1,s_3,s_2}};

    \draw
    (intersection of braid-2-0--braid-2-1
    and braid-3-0--braid-3-1)
   circle[thick,radius=0.15cm];

    \draw
    (intersection of braid-1-3--braid-1-4
    and braid-4-3--braid-4-4)
    circle[thick,radius=0.15cm];

    \node[left] at (braid-1-s) {1};
    \node[left] at (braid-2-s) {2};
    \node[left] at (braid-3-s) {3};
    \node[left] at (braid-4-s) {4};
\end{tikzpicture}}
	\hspace{50pt}
	\scalebox{0.75}[0.6]{
		\begin{tikzpicture}
		\pic[local bounding box=my braid,braid/.cd,
		number of strands=2,
		thick,
		name prefix=braid]
		{braid={s_1}};
		
		\filldraw
		(intersection of braid-2-0--braid-2-1
		and braid-1-0--braid-1-1)
		circle[red,radius=0.1cm];
		
		\node[left] at (braid-1-s) {1};
		\node[left] at (braid-2-s) {2};
		\end{tikzpicture}}
	\hspace{10pt}
	$\xrightarrow{\Psi_2}$
	\hspace{10pt}
        \scalebox{0.75}[0.6]{
\begin{tikzpicture}
    \pic[local bounding box=my braid,braid/.cd,
    number of strands=4,
    thick,
    name prefix=braid]
    {braid={s_2,s_1,s_3,s_2}};

    \draw[black,line width=0.8pt]
    (intersection of braid-2-0--braid-2-1
    and braid-3-0--braid-3-1)
    circle[thick,radius=0.15cm];

    \filldraw[black]
    (intersection of braid-1-1--braid-1-2
    and braid-3-1--braid-3-2)
    circle[radius=0.1cm];

    \filldraw[black]
    (intersection of braid-2-2--braid-2-3
    and braid-4-2--braid-4-3)
    circle[radius=0.1cm];

    \draw[black,line width=0.8pt]
    (intersection of braid-1-3--braid-1-4
    and braid-4-3--braid-4-4)
    circle[thick,radius=0.15cm];

    \node[left] at (braid-1-s) {1};
    \node[left] at (braid-2-s) {2};
    \node[left] at (braid-3-s) {3};
    \node[left] at (braid-4-s) {4};
\end{tikzpicture}}
	\caption{The virtual $2$-cablings of $\sigma_1$ (left) and $\tau_1$ (right): $\Psi_2(\sigma_1)=\tau_2\sigma_1\sigma_3\tau_2$ and $\Psi_2(\tau_1)=\tau_2\tau_1\tau_3\tau_2$. Filled circles indicate crossings arising from the repetition of $\tau_1$, and empty circles indicate additional virtual crossings introduced by cabling.}
	\label{fig-virtual-cabling}
\end{figure}
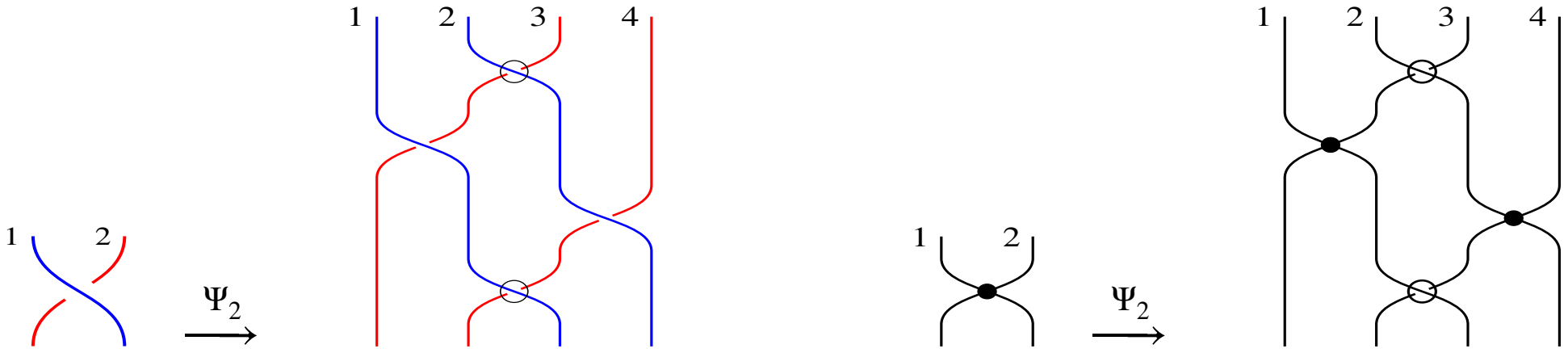
Let $q_{n,f}\in VB_{nf}$ be the virtual braid
defined by
\begin{equation}
q_{n,f}=
\prod_{a=f-1}^{1}
\prod_{i=n}^{2}
\left(
\prod_{j=0}^{(i-1)(f-a)-1}
\tau_{(a-1)n+i+j}
\right) \label{eqn-defn-qnf}
\end{equation}
where the products over $a$ and $i$ are taken
in decreasing order (i.e.  we start with $a=f-1$, the bottom index, and decrease to $a=1$, the top index),  while the product over $j$
is taken in increasing order. As usual, the
rightmost factor acts first. For $n=f=2$, $q_{2,2}=\tau_2$, $\Psi_2(\sigma_1)=
\tau_2(\sigma_1\sigma_3)\tau_2$, $\Psi_2(\tau_1)=
\tau_2(\tau_1\tau_3)\tau_2$.\\
The virtual braid $q_{n,f}$ rearranges the $nf$
strands, initially ordered as:
$1_1,\ldots,1_f,2_1,\ldots,2_f,\ldots,
n_1,\ldots,n_f$,  so that the strands with the same lower index
are grouped together:
$1_1,\ldots,n_1,1_2,\ldots,n_2,\ldots,
1_f,\ldots,n_f$.  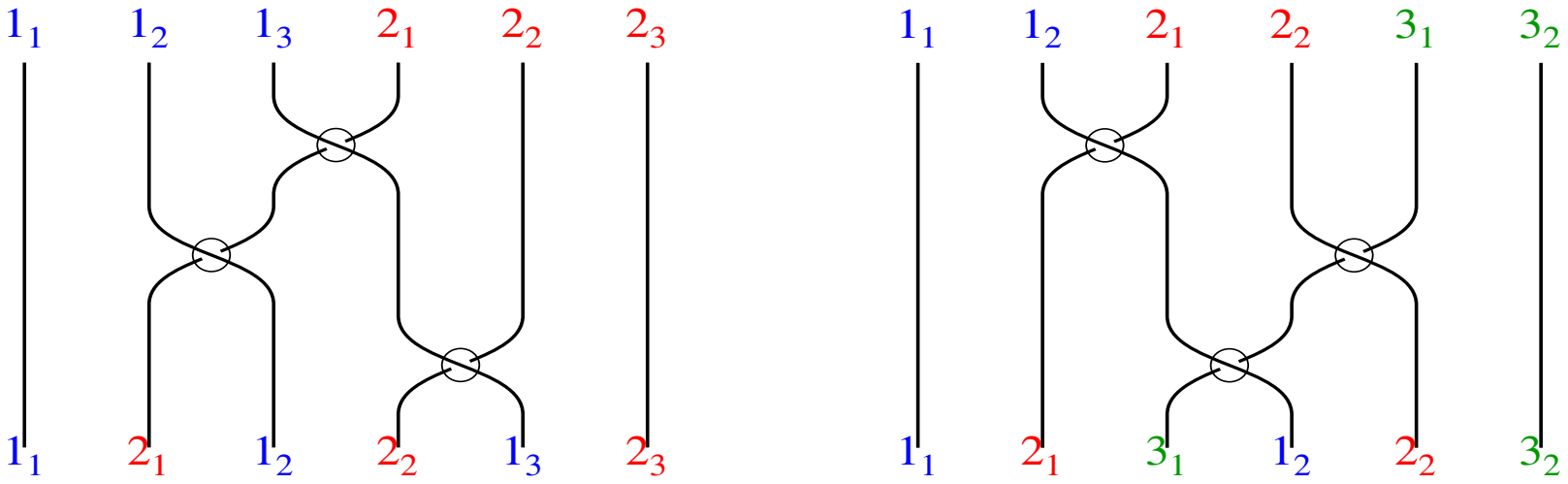
\begin{figure}[H]
	\centering
	\scalebox{0.85}[0.75]{
		\begin{tikzpicture}
		\pic[local bounding box=my braid,braid/.cd,
		number of strands=6,
		thick,
		name prefix=braid]
		{braid={s_3,s_2,s_4}};
		
		\draw
		(intersection of braid-3-0--braid-3-1
		and braid-4-0--braid-4-1)
		circle[thick,radius=0.15cm];
		
		\draw
		(intersection of braid-2-1--braid-2-2
		and braid-4-1--braid-4-2)
		circle[thick,radius=0.15cm];
		
		\draw
		(intersection of braid-3-2--braid-3-3
		and braid-5-2--braid-5-3)
		circle[thick,radius=0.15cm];
		
		\node[above,blue] at (braid-1-s) {$1_1$};
		\node[above,blue] at (braid-2-s) {$1_2$};
		\node[above,blue] at (braid-3-s) {$1_3$};
		\node[above,red] at (braid-4-s) {$2_1$};
		\node[above,red] at (braid-5-s) {$2_2$};
		\node[above,red] at (braid-6-s) {$2_3$};
		
		\node[below,blue] at (braid-1-3) {$1_1$};
		\node[below,red] at (braid-4-3) {$2_1$};
		\node[below,blue] at (braid-2-3) {$1_2$};
		\node[below,red] at (braid-5-3) {$2_2$};
		\node[below,blue] at (braid-3-3) {$1_3$};
		\node[below,red] at (braid-6-3) {$2_3$};
		
		\end{tikzpicture}}
	\hspace{30pt}	
	\scalebox{0.85}[0.75]{
		\begin{tikzpicture}
		\pic[local bounding box=my braid,braid/.cd,
		number of strands=6,
		thick,
		name prefix=braid]
		{braid={s_2,s_4,s_3}};
		
		\draw
		(intersection of braid-2-0--braid-2-1
		and braid-3-0--braid-3-1)
		circle[thick,radius=0.15cm];
		
		\draw
		(intersection of braid-4-1--braid-4-2
		and braid-5-1--braid-5-2)
		circle[thick,radius=0.15cm];
		
		\draw
		(intersection of braid-2-2--braid-2-3
		and braid-5-2--braid-5-3)
		circle[thick,radius=0.15cm];
		
		\node[above,blue] at (braid-1-s) {$1_1$};
		\node[above,blue] at (braid-2-s) {$1_2$};
		\node[above,red] at (braid-3-s) {$2_1$};
		\node[above,red] at (braid-4-s) {$2_2$};
		\node[above,green!60!black] at (braid-5-s) {$3_1$};
		\node[above,green!60!black] at (braid-6-s) {$3_2$};
		
		\node[below,blue] at (braid-1-3) {$1_1$};
		\node[below,red] at (braid-3-3) {$2_1$};
		\node[below,green!60!black] at (braid-5-3) {$3_1$};
		\node[below,blue] at (braid-2-3) {$1_2$};
		\node[below,red] at (braid-4-3) {$2_2$};
		\node[below,green!60!black] at (braid-6-3) {$3_2$};
		
		\end{tikzpicture}}
	\caption{At left, the virtual braid
		$q_{2,3}=\tau_4\tau_2\tau_3\in VB_6$ and at right, 
		$q_{3,2}=\tau_3\tau_4\tau_2\in VB_6$.}
	\label{fig-q23-q32}
\end{figure}
We show that, analogously, to the classical case, the virtual $f$-cabling is an injective homomorphism.
\begin{prop}\label{prop-virtual-cabling}
The virtual $f$-cabling of virtual braids, defined by
\begin{gather*}
    \Psi_f:VB_n\longrightarrow VB_{nf}\\
v\longmapsto q_{n,f}^{-1}v^{\oplus f}q_{n,f}
\end{gather*}
is an injective group homomorphism.
\end{prop}
\begin{proof}
	The map $v\mapsto v^{\oplus f}$ is a group homomorphism, since concatenation is performed independently on each copy of $v$. It is injective, since deleting all strands except those of the first copy recovers $v$. Moreover, conjugation by $q_{n,f}$ is an automorphism of $VB_{nf}$. Hence, $\Psi_f$ is an injective group homomorphism.
\end{proof}
Similarly to the classical case, by composing the virtual $f$-cabling map $\Psi_f$ with a representation of $VB_{nf}$, one obtains a new representation of $VB_n$, which we call a \emph{virtually cabled representation of $VB_n$}. As in the classical case, one can show it can be extended to $VB_\infty$. Moreover, we show that, given an $R$-matrix $R$ and the swap operator $P$, the virtual $f$-cabling of the representation $\rho_{nf}^{R,P}$ coincides with the representation $\rho_n^{\boxtimes^f R,\boxtimes^f P}$. Furthermore, this representation is equivalent to the $f$-th tensor power of $\rho_n^{R,P}$.
\begin{thm}\label{thm-virtual-cabling-repn-ts}
	Let $V$ be a finite-dimensional vector space,
	$R$ an $R$-matrix on
	$V\otimes V$ and $P$ the flip operator on
	$V\otimes V$. Let $n,f\geq 2$ and set
	$W=V^{\otimes f}$. Then
	\begin{enumerate}
		\item The representation of $VB_n$ associated with
		$(\boxtimes^f R,\boxtimes^f P)$ coincides with
		the virtually cabled representation, that is,
		$	\rho_n^{\boxtimes^f R,\boxtimes^f P}\,
		=\,\rho_{nf}^{R,P}\circ\Psi_f$, as described in the following commutative diagram:\\
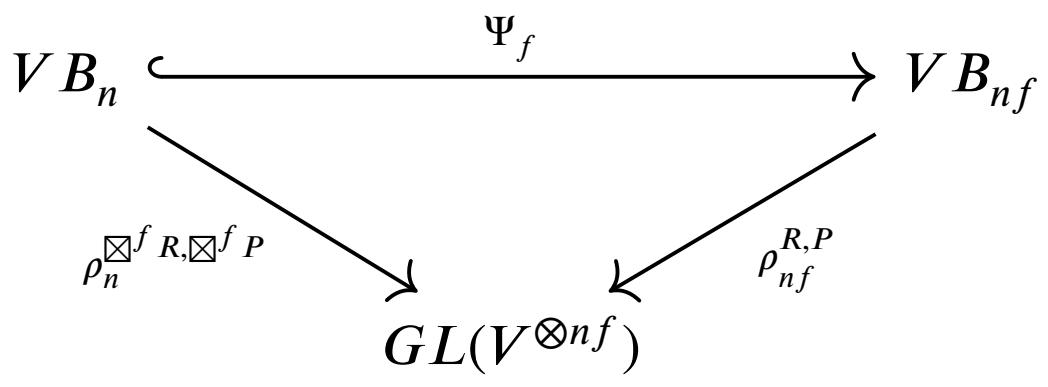
		\begin{figure}[H]
			\centering
			\begin{tikzcd}[column sep=large, row sep=large]
			VB_n
			\arrow[rr,hook,"\Psi_f"]
			\arrow[dr,swap,
			"\rho_n^{\boxtimes^f R,\boxtimes^f P}"]
			& & VB_{nf}
			\arrow[dl,"\rho_{nf}^{R,P}"]
			\\
			& GL(V^{\otimes nf}) &
			\end{tikzcd}
		\end{figure}
		\item The representations
		$\rho_n^{\boxtimes^f R,\boxtimes^f P}$ and
		$(\rho_n^{R,P})^{\otimes f}$ are equivalent. That is,  for each $v\in VB_n$:
		\begin{equation}\label{eq-virtual-cabled-conjugation}
		\begin{aligned}
		\rho_n^{\boxtimes^f R,\boxtimes^f P}(v)
		={}&\rho_{nf}^{R,P}(q_{n,f})^{-1}
		&\cdot\left(\rho_n^{R,P}(v)\right)^{\otimes f}
		\cdot\rho_{nf}^{R,P}(q_{n,f}).
		\end{aligned}
		\end{equation}
		Furthermore, 	$\operatorname{Tr}
		\left(
		\rho_n^{\boxtimes^f R,\boxtimes^f P}(v)
		\right)
		=
		\left(
		\operatorname{Tr}
		\left(\rho_n^{R,P}(v)\right)
		\right)^f$.
	\end{enumerate}
\end{thm}
\begin{proof}
$(1)$ By Prop. \ref{prop-virtual-cabling},
	$\Psi_f$ is a  homomorphism,  hence
	$\rho_{nf}^{R,P}\circ\Psi_f$ is a representation
	of $VB_n$. \\
    We show that 
 $L=\rho_n^{\boxtimes^f R,\boxtimes^f P}$ and  $M=\rho_{nf}^{R,P}\circ\Psi_f$ act on the generators of $VB_n$, $\sigma_i, \tau_i$, $1 \leq i \leq n-1$, in the same way.
 The permutation $q_{n,f}$ groups together the strands with the same lower index. Hence, after conjugation by $q_{n,f}$, the $f$ copies of $\sigma_i$ (respectively $\tau_i$) act only on the $i$-th and $(i+1)$-st blocks of $f$ strands, with the identity acting on the remaining blocks. It therefore suffices to consider the case $n=2$,  with $q_{2,f}=\prod_{a=f-1}^{1}
\left(
\tau_{2a}\cdots
\tau_{f+a-1}
\right)$. We denote by $Q_{2,f}=\rho_{2f}^{R,P}(q_{2,f})$, and compute:
\begin{gather*}
\left\{
\begin{array}{l}
  L(\sigma_1)=\rho_2^{\boxtimes^f R,\boxtimes^f P}(\sigma_1)=\, \boxtimes^f R\\
 M(\sigma_1)=\rho_{2f}^{R,P}\circ\Psi_f(\sigma_1)=\rho_{2f}^{R,P}(q_{2,f}^{-1}\sigma_1^{\oplus f}q_{2,f})=Q_{2,f}^{-1}R^{\otimes f}Q_{2,f}  \\
\end{array}
\right.\\
\left\{
\begin{array}{l}
  L(\tau_1)=\rho_2^{\boxtimes^f R,\boxtimes^f P}(\tau_1)=\, \boxtimes^f P\\
  M(\tau_1)=\rho_{2f}^{R,P}\circ\Psi_f(\tau_1)=\rho_{2f}^{R,P}(q_{2,f}^{-1}\tau_1^{\oplus f}q_{2,f})=Q_{2,f}^{-1}P^{\otimes f}Q_{2,f}\\
\end{array}
\right.
\end{gather*}
From the definition of $q_{2,f}$,  $Q_{2,f}=\prod_{a=f-1}^{1}(P_{2a}\cdots P_{f+a-1})$. Rearranging the factors using the commutation relations $P_iP_j=P_jP_i$ for $|i-j|\geq 2$, we obtain for $Q_{2,f}$ a similar formula as in $(\ref{eqn-formula-TS-R})$. Indeed:
\[Q_{2,f}=(P_2P_4\cdots P_{2f-2})\cdots(P_{f-2}P_fP_{f+2})(P_{f-1}P_{f+1})P_f.\]
Since $P_i^{-1}=P_i$, we have
$Q_{2,f}^{-1}=P_f(P_{f-1}P_{f+1})(P_{f-2}P_fP_{f+2})\cdots(P_2P_4\cdots P_{2f-2}).$ So, $L=M$. Note that from Lemma \ref{lem-inverse-of-primitive-also-primitive}$(i)$, $\boxtimes^f P\,=\, K_{d^f,d^f}$.\\
$(2)$ For $v\in VB_n$,  $v^{\oplus f}$ consists of
	$f$ copies of $v$ acting on disjoint sets of strands, so from $(1)$:	\\
$	\rho_n^{\boxtimes^f R,\boxtimes^f P}(v)\,
	=\,\rho_{nf}^{R,P}(\Psi_f(v))
	\,=\,\rho_{nf}^{R,P}
	(q_{n,f}^{-1}v^{\oplus f}q_{n,f})\,
	=\rho_{nf}^{R,P}(q_{n,f})^{-1}
	\left(\rho_n^{R,P}(v)\right)^{\otimes f}
	\rho_{nf}^{R,P}(q_{n,f})$. The equality of the traces then follows from the invariance of the trace under conjugation and its multiplicative property with respect to the tensor product.
\end{proof}
\section{Virtual link invariants}
Having constructed representations of virtual braid groups from $R$-matrices, we establish sufficient conditions for extending Turaev's construction to virtual links. We illustrate our construction with a family of $R$-matrices and relate the resulting invariant of virtual knots to Kauffman's odd writhe. Finally, we relate the invariants associated with $R$ to those associated with its iterated TS products.
\subsection{Extension of classical knot invariants to virtual knots}
Several notions from classical knot theory, including the fundamental group, the quandle and the Jones polynomial, extend to virtual knots \cite{kauf-virtual,goussarov-polyac}. The Alexander and Markov theorems also admit extensions to the virtual setting \cite{kamada2004,kamada2007,kauffman-lambropoulou2006}. We recall Kamada's formulation of these theorems, which will be used in the proof of Theorem~\ref{thm-repn-vbn-invariant}.

\begin{thm}[\cite{kamada2007}]\label{thm-kamada-virtual-invariant}
Every oriented virtual link is the closure of a virtual braid. Two virtual braids have isotopic oriented closures if and only if they are related by braid relations and the following moves and their inverses: conjugation, right real or virtual stabilization, and right and left virtual exchange.

Writing $\iota_R,\iota_L:VB_n\to VB_{n+1}$ for the embeddings obtained by adding a strand on the right and on the left, respectively, the exchange moves are, for $v_1,v_2\in VB_n$,
\begin{align*}
\iota_R(v_1)\sigma_n^{-1}\iota_R(v_2)\sigma_n
&\sim\iota_R(v_1)\tau_n\iota_R(v_2)\tau_n,\\
\iota_L(v_1)\sigma_1^{-1}\iota_L(v_2)\sigma_1
&\sim\iota_L(v_1)\tau_1\iota_L(v_2)\tau_1.
\end{align*}
\end{thm}
The Jones polynomial extends to virtual knots and links via the usual bracket construction, in which only classical crossings are smoothed and contribute to the writhe of the diagram. We refer to \cite{kauf-virtual} for details and several  interesting and illustrative examples.
\subsection{Virtual link invariants from $R$-matrices}
In the classical case, the Jones polynomial can also be obtained from Formula~(\ref{eqn-formula-inv}) using the enhanced YBE pair $(R_J,\mu_J)$ associated with the Jones polynomial. In view of Theorem~\ref{thm-1-1-correspondence-ts-virtual}, it is natural to ask whether an analogous construction based on the representation $\rho_n^{R,P}$ yields invariants of virtual links.

Generalizations of Turaev's construction to the virtual setting have been considered by Kamada \cite{kamada2004} and by Kauffman and Lambropoulou \cite{kauffman-lambropoulou2006}. Kamada constructs invariants of virtual braids that are not necessarily preserved under the virtual exchange moves. Kauffman and Lambropoulou describe a normalized weighted trace construction based on matrix representations of virtual braid groups, including the particular case where virtual crossings are represented by flip operators. In this case, invariance under virtual stabilization requires additional conditions. While their approach is based on diagrammatic matrix relations arising from the virtual $L$-moves, we use Kamada's formulation of the virtual Markov theorem to establish explicit sufficient algebraic conditions on the enhanced YBE pairs $(R,\mu)$ and $(P,\mu)$ under which the corresponding normalized trace defines a virtual link invariant. In particular, we reduce the verification of invariance under the right and left virtual exchange moves to partial trace identities involving operators on $V\otimes V$, independently of the number of strands of the braid. We first investigate the form of a common enhancement $\mu$.

\begin{lem}\label{lem-pmu-enhanced}
Let $V$ be a vector space of dimension $d$ over a field $\mathbb{F}$, let $R$ be an $R$-matrix on $V\otimes V$, and let $\mu\in\operatorname{End}(V)$ be nonzero. Suppose $\alpha,\alpha_P,\beta$ are invertible scalars satisfying
\begin{gather*}
\operatorname{Tr}_2(P^{\pm1}\mu^{\otimes2})=\alpha_P^{\pm1}\beta\mu,\\
\operatorname{Tr}_2(R^{\pm1}\mu^{\otimes2})=\alpha^{\pm1}\beta\mu.
\end{gather*}
Then $\alpha_P^2=1$ and $\mu^2=\alpha_P\beta\mu$. If $\mu$ is invertible, then $\mu=\alpha_P\beta I_d$ and $\operatorname{Tr}_2(R^{\pm1})=\alpha_P\alpha^{\pm1}I_d$.
\end{lem}

\begin{proof}
Since $P=P^{-1}$ and $\mu\neq0$, the first two identities imply $\alpha_P=\alpha_P^{-1}$. Moreover, a straightforward computation shows that $\operatorname{Tr}_2(P(\mu\otimes\mu))=\mu^2$, so $\mu^2=\alpha_P\beta\mu$. If $\mu$ is invertible, we obtain $\mu=\alpha_P\beta I_d$. Substituting this expression into the enhancement identities for $R^{\pm1}$ yields $\operatorname{Tr}_2(R^{\pm1})=\alpha_P\alpha^{\pm1}I_d$.
\end{proof}

We now give sufficient conditions, expressed in terms of partial traces of operators on $V\otimes V$, under which the representation $\rho_n^{R,P}$ yields an invariant of virtual links.

\begin{thm}\label{thm-repn-vbn-invariant}
Let $V$ be a vector space of dimension $d$ over a field $\mathbb{F}$ and let $R$ be an $R$-matrix on $V\otimes V$. Let $\alpha,\beta$ be invertible scalars. Assume that $\mu=\beta I_d$, and the following enhancement identities:
\begin{gather*}
\operatorname{Tr}_2(R^{\pm1}\mu^{\otimes2})=\alpha^{\pm1}\beta\mu,\\
\operatorname{Tr}_2(P\mu^{\otimes2})=\beta\mu.
\end{gather*}
Assume further that, for every $X\in M_d(\mathbb{F})$,
\begin{align}
\operatorname{Tr}_2\bigl(R^{-1}(X\otimes I_d)R\bigr)
&=\operatorname{Tr}(X)I_d,\label{eq:two-right}\\
\operatorname{Tr}_1\bigl(R^{-1}(I_d\otimes X)R\bigr)
&=\operatorname{Tr}(X)I_d.\label{eq:two-left}
\end{align}
Let $\epsilon:VB_n\to\mathbb{Z}$ be the group homomorphism defined by $\epsilon(\sigma_i)=1$ and $\epsilon(\tau_i)=0$. Then
\begin{equation}\label{eqn-defn-i-virtual}
I_n^{R,P}(v)=\alpha^{-\epsilon(v)}\beta^{-n}
\operatorname{Tr}(\rho_n^{R,P}(v)\mu^{\otimes n})
\qquad v\in VB_n,
\end{equation}
is invariant under all virtual Markov moves and hence defines an invariant of oriented virtual links.
\end{thm}

Since $\mu=\beta I_d$, the enhancement identities reduce to $\operatorname{Tr}_2(R^{\pm1})=\alpha^{\pm1}I_d$, from Lemma \ref{lem-pmu-enhanced},  and the invariant takes then the simpler form: $I_n^{R,P}(v)=\alpha^{-\epsilon(v)}\operatorname{Tr}(\rho_n^{R,P}(v)).$ The enhancement identities ensure invariance under classical and virtual stabilization, while conditions (\ref{eq:two-right}) and (\ref{eq:two-left}) ensure invariance under the right and left virtual exchange moves, respectively. The proof of Theorem \ref{thm-repn-vbn-invariant} is given in the Appendix.

As a consequence of Theorems ~\ref{thm-virtual-cabling-repn-ts} and \ref{thm-repn-vbn-invariant}, we obtain a relationship between the virtual link invariants associated with $R$ and those associated with its iterated TS products. Indeed, if $I_n^{R,P}$ defines a virtual link invariant with weight $\mu$ and parameters $\alpha,\beta$, then the normalized trace associated with $(\boxtimes^f R,\boxtimes^f P)$, weight $\mu^{\otimes f}$ and parameters $\alpha^f,\beta^f$ satisfies $\operatorname{Tr}\left(\rho_n^{\boxtimes^f R,\boxtimes^f P}(v)(\mu^{\otimes f})^{\otimes n}\right)
=\left(\operatorname{Tr}(\rho_n^{R,P}(v)\mu^{\otimes n})\right)^f.$
Taking into account the normalization factors, we obtain
$I_n^{\boxtimes^f R,\boxtimes^f P}(v)=\left(I_n^{R,P}(v)\right)^f$, that is, the resulting virtual link invariant cannot have greater distinguishing power than the original one.

We now investigate whether the classical Jones pair is a candidate for Theorem \ref{thm-repn-vbn-invariant}. Recall that the pair $(R_J,\mu_J)$, with coefficients in $\mathbb{Z}[\sqrt{t},\frac{1}{\sqrt{t}}]$, is given by $(\ref{eqn-R-jones})$, where $\operatorname{Tr}_2(R_J^{\pm1}\mu_J^{\otimes2})=(\sqrt{t})^{\mp1}\sqrt{t}\mu$:
\begin{equation}\label{eqn-R-jones}
R_J=\begin{pmatrix}
1&0&0&0\\
0&0&-\sqrt{t}&0\\
0&-\sqrt{t}&1-t&0\\
0&0&0&1
\end{pmatrix}
\qquad\textrm{and}\qquad
\mu_J=\begin{pmatrix}
1&0\\
0&t
\end{pmatrix}
\end{equation}

Although $(R_J,\mu_J)$ is an enhanced YBE pair, Lemma~\ref{lem-pmu-enhanced} implies that $(P,\mu_J)$ is not enhanced for $t\neq1$, since $\mu_J$ is invertible but not scalar. More generally, for $t\neq0,1$, there is no invertible $\mu$ such that both $(R_J,\mu)$ and $(P,\mu)$ are enhanced YBE pairs. Nonzero singular common enhancements do exist, for instance $\mu=\operatorname{diag}(1,0)$ and $\mu=\operatorname{diag}(0,1)$, but both yield the constant invariant $1$.

An infinite family of $R$-matrices yielding a nontrivial invariant is the family $H_{1,4}$ \cite{MaityEtAl2024}, consisting of matrices of the form
$$R_{1,4}=\begin{pmatrix}
0&0&0&p\\
0&k&0&0\\
0&0&k&0\\
q&0&0&0
\end{pmatrix},$$
with entries in $\mathbb{C}$ and $pqk\neq 0$. The pairs $(R_{1,4},\mu)$ and $(P,\mu)$, with $\mu=I_2$, are both enhanced, since $\operatorname{Tr}_2(R_{1,4}^{\pm1})=k^{\pm1}I_2$ and $\operatorname{Tr}_2(P)=I_2$. Moreover, a direct computation shows that they satisfy $(\ref{eq:two-right})$ and $(\ref{eq:two-left})$. Thus, from Theorem~\ref{thm-repn-vbn-invariant}, $I_n(v)=k^{-\epsilon(v)}\operatorname{Tr}(\rho_n(v))$ defines an invariant of virtual links. Furthermore, whenever $k^2\neq pq$, this invariant is nontrivial. Indeed, $I_2(\tau_1)=I_2(\sigma_1)=2$, whereas $I_2(\sigma_1^{-1}\tau_1\sigma_1^{-1})=\frac{2k^2}{pq}\neq 2$. Hence, the invariant distinguishes the 
virtual knot trefoil, which is the closure of $\sigma_1^{-1}\tau_1\sigma_1^{-1}$,  from the unknot. Furthermore,  the invariant distinguishes the 
virtual knot trefoil from its mirror image. Indeed, $I_2(\sigma_1\tau_1\sigma_1)=\frac{2pq}{k^2}$, where the closures of $\sigma_1^{-1}\tau_1\sigma_1^{-1}$ and $\sigma_1\tau_1\sigma_1$ are mirror images of each other. One can also obtain a Laurent polynomial invariant by choosing $p(t)=t^{m_p}$, $q(t)=t^{m_q}$ and $k(t)=t^{m_k}$, with $m_p,m_q,m_k\in\mathbb{Z}$. For instance, taking $p(t)=t$ and $q(t)=k(t)=1$, we obtain $I_2(\tau_1)=I_2(\sigma_1)=2$, whereas $I_2(\sigma_1^{-1}\tau_1\sigma_1^{-1})=\frac{2}{t}$ and $I_2(\sigma_1\tau_1\sigma_1)=2t$.
\subsection{Relation to Kauffman's odd writhe}
We establish an explicit relationship between the invariant associated with $H_{1,4}$ and Kauffman's odd writhe \cite{kauffman2004selflinking}. Recall that a classical crossing is encountered twice when traversing an oriented virtual knot diagram. It is called \emph{odd} if the number of classical crossing encounters between its two occurrences is odd. The \emph{odd writhe} $J_{\mathrm{odd}}(K)$ is the sum of the signs of the odd crossings and is an invariant of virtual knots.

For a virtual braid $v\in VB_n$ whose closure is a virtual knot $K$, we show that
$$I_n^{R_{1,4},P}(v)=2\left(\frac{pq}{k^2}\right)^{J_{\mathrm{odd}}(K)/2}$$
The proof is given in the appendix. Since the odd writhe vanishes for classical knots, $I_n^{R_{1,4},P}(v)\neq 2$ implies that $K$ is nonclassical. Moreover, if $pq/k^2$ is not a root of unity, the two invariants have exactly the same distinguishing power on virtual knots.
\section*{Conclusion}
The relationship established between classical cabling and the Tracy–Singh product provides a geometric interpretation of the latter in terms of virtual braids. This interpretation relates the associated representations and virtual link invariants to those of the original Yang–Baxter operators. Despite this relationship, the two constructions behave differently with respect to quantum entanglement. A question that remains open in the present work is whether classical cabling always preserves the entangling property of unitary solutions of the Yang–Baxter equation.
\appendix
\section{Proofs of Proposition \ref{prop-ts-cabling-same-circuit} and Theorem \ref{thm-repn-vbn-invariant}}
In this appendix, we provide the proof of the relationship between the representing circuits of classical cabling and the iterated TS product and  the proof of the invariance under the virtual Markov moves.
\subsection{Proof of Proposition \ref{prop-ts-cabling-same-circuit}}
\begin{proof}[Proof of Proposition \ref{prop-ts-cabling-same-circuit}]
Let $R$ be an $R$-matrix on $V\otimes V$, where $\dim(V)=d$. Equation (\ref{eqn-formula-TS-R}) follows from the definition of cabling and Equation (\ref{eqn-formula-cabling-R}). It therefore remains to establish Equation (\ref{eqn-ts-f}).\\
The proof is by induction on $f$. For $f=2$, Proposition~\ref{prop-box-cd-tensor-cd} gives $\boxtimes^2 R=P_2(R\otimes R)P_2.$\\
Assume now that the claim holds for $f\geq 2$. By the associativity of the TS and Proposition ~\ref{prop-box-cd-tensor-cd}:
\begin{gather*}
\boxtimes^{f+1}R=\,(\boxtimes^f R)\boxtimes R
=\,(I_{d^f}\otimes K_{d,d^f}\otimes I_d)(\boxtimes^f R\otimes R)(I_{d^f}\otimes K_{d^f,d}\otimes I_d).
\end{gather*}
The commutation matrix $K_{d,d^f}$ moves the last tensor factor of $V^{\otimes(f+1)}$ to the first position, preserving the order of the other factors. Thus, on $V^{\otimes(f+1)}$, we have $K_{d,d^f}=P_1\cdots P_f$ and $K_{d^f,d}=P_f\cdots P_1$. Consequently, on $V^{\otimes 2(f+1)}$, $I_{d^f}\otimes K_{d,d^f}\otimes I_d=P_{f+1}\cdots P_{2f}$ and $I_{d^f}\otimes K_{d^f,d}\otimes I_d=P_{2f}\cdots P_{f+1}.$ So:
\begin{gather*}
\boxtimes^{f+1}R=(P_{f+1}\cdots P_{2f})P_f(P_{f-1}P_{f+1})\cdots(R^{\otimes(f+1)})\cdots(P_{f-1}P_{f+1})P_f(P_{2f}\cdots P_{f+1})\\
=P_{f+1}(P_fP_{f+2})(P_{f-1}P_{f+1}P_{f+3})\cdots(R^{\otimes(f+1)})\cdots(P_{f-1}P_{f+1}P_{f+3})(P_fP_{f+2})P_{f+1},
\end{gather*}
by the induction hypothesis, where the peripheral layers are truncated as in Equation (\ref{eqn-ts-f}).\\
The last equality follows from the commutativity relations $P_iP_j=P_jP_i$ whenever $|i-j|\geq 2$. Indeed, for $2\leq r\leq f$, the operator $P_{f+r}$ commutes with all the operators in the first $r-1$ peripheral layers on the left of $R^{\otimes f}$ in the expression of $\boxtimes^f R$. It can therefore be moved into the $(r-1)$-st layer, while $P_{f+1}$ forms the first layer of the new circuit. The peripheral layers on the right are obtained by reversing the order of those on the left. This gives precisely Equation (\ref{eqn-ts-f}), with $f$ replaced by $f+1$, and completes the induction.
\end{proof}
\subsection{Proof of Theorem \ref{thm-repn-vbn-invariant}}
The proof of Theorem~\ref{thm-repn-vbn-invariant} relies on the properties of the partial trace and on two trace identities associated with the virtual exchange moves. We first establish these identities, which allow us to reduce the invariance under the exchange moves to conditions on operators acting on $V\otimes V$.
\begin{prop}[{\cite[p.~531]{turaev}}]\label{lem-turaev-properties}
Let $F,G,H,K$ be endomorphisms of $V^{\otimes(n+1)}$, $V^{\otimes n}$, $V^{\otimes 2}$ and $V^{\otimes(n-1)}$, respectively. Then the following properties hold:
\begin{enumerate}[(i)]
\item $\operatorname{Tr}(F)=\operatorname{Tr}(\operatorname{Tr}_{n+1}(F))=\operatorname{Tr}(\operatorname{Tr}_1(F))$.
\item $\operatorname{Tr}_{n+1}((G\otimes Id_V)F)=G\operatorname{Tr}_{n+1}(F)$.
\item $\operatorname{Tr}_{n+1}(F(G\otimes Id_V))=\operatorname{Tr}_{n+1}(F)G$.
\item $\operatorname{Tr}_{n+1}(K\otimes H)=K\otimes\operatorname{Tr}_2(H)$.
\item The corresponding identities for the partial trace with respect to the first tensor factor are
\begin{gather*}
\hspace{-40pt}\operatorname{Tr}_1((Id_V\otimes G)F)=G\operatorname{Tr}_1(F),\;\;
\operatorname{Tr}_1(F(Id_V\otimes G))=\operatorname{Tr}_1(F)G,\;\;
\operatorname{Tr}_1(H\otimes K)=\operatorname{Tr}_1(H)\otimes K.
\end{gather*}
\end{enumerate}
\end{prop}
The following lemma gives sufficient conditions for the trace identities associated with the virtual exchange moves. By linearity, these conditions need only be checked on the elementary matrices $E_{ij}$.
\begin{lem}\label{lem:exchange}
Let $R$ be an automorphism of $V\otimes V$ and assume that, for every $X\in\operatorname{End}(V)$,
$$\operatorname{Tr}_2(R^{-1}(X\otimes Id_V)R)=\operatorname{Tr}(X)Id_V,\qquad
\operatorname{Tr}_1(R^{-1}(Id_V\otimes X)R)=\operatorname{Tr}(X)Id_V.$$
Then, for every $A,B\in\operatorname{End}(V^{\otimes n})$, the following equalities hold:
\begin{align}
\operatorname{Tr}((A\otimes Id_V)R_n^{-1}(B\otimes Id_V)R_n)
&=\operatorname{Tr}((A\otimes Id_V)P_n(B\otimes Id_V)P_n),\label{eq:right-exchange}\\
\operatorname{Tr}((Id_V\otimes A)R_1^{-1}(Id_V\otimes B)R_1)
&=\operatorname{Tr}((Id_V\otimes A)P_1(Id_V\otimes B)P_1).\label{eq:left-exchange}
\end{align}
\end{lem}

\begin{proof}
First, we prove Equation (\ref{eq:right-exchange}).  By properties (i) and (ii) of Prop. ~\ref{lem-turaev-properties}, we have \\
$\operatorname{Tr}((A\otimes Id_V)R_n^{-1}(B\otimes Id_V)R_n)
=\operatorname{Tr}(A\operatorname{Tr}_{n+1}(R_n^{-1}(B\otimes Id_V)R_n))$  \\
$\operatorname{Tr}((A\otimes Id_V)P_n(B\otimes Id_V)P_n)=\operatorname{Tr}(A\operatorname{Tr}_{n+1}(P_n(B\otimes Id_V)P_n))$. \\
We show that, under the assumptions,  $\operatorname{Tr}_{n+1}(R_n^{-1}(B\otimes Id_V)R_n)=\,\operatorname{Tr}_{n+1}(P_n(B\otimes Id_V)P_n)$.\\
Write $B=\sum_j B_j\otimes X_j$, where $B_j\in\operatorname{End}(V^{\otimes(n-1)})$ and $X_j\in\operatorname{End}(V)$. Using $R_n= Id_V^{\otimes n-1}\otimes R$, property (iv) of Proposition~\ref{lem-turaev-properties}, and  the first assumption on $R$, we have:
\begin{gather*}
\operatorname{Tr}_{n+1}(R_n^{-1}(B\otimes Id_V)R_n)
=\,\sum_j B_j\otimes\operatorname{Tr}_2(R^{-1}(X_j\otimes Id_V)R)
=\,\sum_j B_j\otimes\operatorname{Tr}(X_j)Id_V.
\end{gather*}
On the other hand, since $P(X_j\otimes Id_V)P=Id_V\otimes X_j$, we have
\begin{gather*}
\operatorname{Tr}_{n+1}(P_n(B\otimes Id_V)P_n)
=\,\sum_j B_j\otimes\operatorname{Tr}_2(Id_V\otimes X_j)
=\,\sum_j B_j\otimes\operatorname{Tr}(X_j)Id_V.
\end{gather*}
Thus, the two partial traces are equal, which  proves Equation (\ref{eq:right-exchange}).
Equation (\ref{eq:left-exchange}) follows analogously by writing $B=\sum_j X_j\otimes B_j$, taking the partial trace with respect to the first tensor factor, using the second assumption on $R$, the identity $P(Id_V\otimes X_j)P=X_j\otimes Id_V$, and properties (i) and (v) of Prop. \ref{lem-turaev-properties}.
\end{proof}

\begin{proof}[Proof of Theorem \ref{thm-repn-vbn-invariant}]
We establish invariance under the virtual Markov moves of Theorem~\ref{thm-kamada-virtual-invariant}. For simplicity, we write $I_n$ and $\rho_n$ instead of $I_n^{R,P}$ and $\rho_n^{R,P}$, respectively. Since $\mu=\beta Id_V$, $(\ref{eqn-defn-i-virtual})$ reduces to:
\begin{equation}
I_n(v)=\alpha^{-\epsilon(v)}\operatorname{Tr}(\rho_n(v))\;\;\;\textrm{with}\;\;\;
\operatorname{Tr}_2(R^{\pm1})=\alpha^{\pm1}Id_V\;\;\;\textrm{and}\;\;\;\operatorname{Tr}_2(P)=Id_V
\end{equation}

\medskip
\noindent
$(1)$ \emph{Conjugation.} Let $v,w\in VB_n$. Since $\epsilon(wvw^{-1})=\epsilon(v)$, the invariance under conjugation follows from the cyclicity of the trace: $\operatorname{Tr}(\rho_n(w)\rho_n(v)\rho_n(w)^{-1})=\operatorname{Tr}(\rho_n(v)).$
Consequently, $I_n(wvw^{-1})=I_n(v)$.\\
$(2)$ \emph{Classical stabilization.} Let $v\in VB_n$, identified with its right embedding $\iota_R(v)$ in $VB_{n+1}$ (with a trivial strand on the right). Using properties (i), (ii) and (iv) of Proposition~\ref{lem-turaev-properties} and  the enhancement identities:
\begin{gather*}
\operatorname{Tr}(\rho_{n+1}(v\sigma_n^{\pm1}))
=\operatorname{Tr}((\rho_n(v)\otimes Id_V)R_n^{\pm1})
=\operatorname{Tr}(\rho_n(v)\operatorname{Tr}_{n+1}(R_n^{\pm1}))\\
=\operatorname{Tr}(\rho_n(v)(Id_V^{\otimes(n-1)}\otimes\operatorname{Tr}_2(R^{\pm1})))
=\alpha^{\pm1}\operatorname{Tr}(\rho_n(v)),
\end{gather*}
Since $\epsilon(v\sigma_n^{\pm1})=\epsilon(v)\pm1$, we have
$I_{n+1}(v\sigma_n^{\pm1})=\alpha^{-\epsilon(v)\mp1}\alpha^{\pm1}\operatorname{Tr}(\rho_n(v))=I_n(v).$\\
$(3)$ \emph{Virtual stabilization.} Replacing $R_n^{\pm1}$ by $P_n$ in the preceding computation and using $\operatorname{Tr}_2(P)=Id_V$, we obtain $\operatorname{Tr}(\rho_{n+1}(v\tau_n))=\operatorname{Tr}(\rho_n(v)).$ Since $\epsilon(v\tau_n)=\epsilon(v)$, it follows that $I_{n+1}(v\tau_n)=I_n(v)$. By invariance under conjugation, we also have $I_{n+1}(\sigma_n^{\pm1}v)=I_{n+1}(\tau_nv)=I_n(v)$.\\
$(4)$ \emph{Right virtual exchange move.} Let $v_1,v_2\in VB_n$. Set $A=\rho_n(v_1)$, $B=\rho_n(v_2)$. As
$\epsilon(\iota_R(v_1)\sigma_n^{-1}\iota_R(v_2)\sigma_n)
=\epsilon(\iota_R(v_1)\tau_n\iota_R(v_2)\tau_n)
=\epsilon(v_1)+\epsilon(v_2)$, it suffices to prove that $\operatorname{Tr}((A\otimes Id_V)R_n^{-1}(B\otimes Id_V)R_n)
=\operatorname{Tr}((A\otimes Id_V)P_n(B\otimes Id_V)P_n).$
This follows from assumption (\ref{eq:two-right}) and Equation (\ref{eq:right-exchange}) of Lemma~\ref{lem:exchange}.\\
$(5)$ \emph{Left virtual exchange move.}  As in the preceding case, the two braids involved in the left virtual exchange move have the same exponent sum. With the same notation as above, it therefore suffices to prove that $\operatorname{Tr}((Id_V\otimes A)R_1^{-1}(Id_V\otimes B)R_1)
=\operatorname{Tr}((Id_V\otimes A)P_1(Id_V\otimes B)P_1).$
This follows from assumption (\ref{eq:two-left}) and Equation (\ref{eq:left-exchange}) of Lemma~\ref{lem:exchange}. The exchange moves with the signs of the classical crossings reversed follow from the above equalities by interchanging $v_1$ and $v_2$ and using invariance under conjugation.\\ We have thus established invariance under all the virtual Markov moves. By the virtual Markov theorem, $I_n^{R,P}$ defines an invariant of oriented virtual links.
\end{proof}

\begin{rem}
If we allow $\mu$ to be noninvertible, we may also consider non-scalar enhancements. In this case, sufficient conditions for invariance under the right and left virtual exchange moves are, respectively, that for every $X\in\operatorname{End}(V)$,
\begin{gather*}
\operatorname{Tr}_2(R^{-1}(X\otimes Id_V)R\mu^{\otimes 2})
=\operatorname{Tr}_2(P(X\otimes Id_V)P\mu^{\otimes 2}),\\
\operatorname{Tr}_1(R^{-1}(Id_V\otimes X)R\mu^{\otimes 2})
=\operatorname{Tr}_1(P(Id_V\otimes X)P\mu^{\otimes 2}).
\end{gather*}
The sufficiency of these conditions follows from the same argument as in Lemma~\ref{lem:exchange}, with the additional weight $\mu^{\otimes(n+1)}$ in the trace. For the reversed exchange moves, we use the commutation of the represented braids with this weight and the cyclicity of the trace. The conditions ensuring invariance under conjugation and classical and virtual stabilization must also be satisfied. In particular, the virtual stabilization condition becomes $\mu^2=\beta\mu$.
\end{rem}
\subsection{Proof of the formula $I_n^{R_{1,4},P}(v)=2\left(\frac{pq}
{k^2}\right)^{J_{\mathrm{odd}}(K)/2}$ in the case of virtual knots}
Recall that $I_n^{R_{1,4},P}(v)=k^{-\epsilon(v)}\operatorname{Tr}(\rho_n^{R_{1,4},P}(v))$. Replacing $R_{1,4}$ by $\widetilde R=k^{-1}R_{1,4}$ introduces a factor $k^{-1}$ at each positive classical crossing and a factor $k$ at each negative classical crossing, while leaving the virtual crossings unchanged. Hence,
$\rho_n^{\widetilde R,P}(v)=k^{-\epsilon(v)}\rho_n^{R_{1,4},P}(v).$\\
Set $z=\sqrt{pq}/k$ and let $D=\operatorname{diag}(d,1)$, where $d^2=p/\sqrt{pq}$. Conjugating $\widetilde R$ by $D\otimes D$, we obtain
$S=(D\otimes D)^{-1}\widetilde R(D\otimes D)=
\begin{pmatrix}
0&0&0&z\\
0&1&0&0\\
0&0&1&0\\
z&0&0&0
\end{pmatrix}.$
Since $P$ commutes with $D\otimes D$, the representations $\rho_n^{\widetilde R,P}$ and $\rho_n^{S,P}$ are conjugate by $D^{\otimes n}$. Thus, by the invariance of the trace under conjugation:
\begin{align*}
I_n^{R_{1,4},P}(v)
=\,k^{-\epsilon(v)}\operatorname{Tr}(\rho_n^{R_{1,4},P}(v))
=\,\operatorname{Tr}(\rho_n^{\widetilde R,P}(v))
=\,\operatorname{Tr}(\rho_n^{S,P}(v)).
\end{align*}
It therefore suffices to compute the trace of $\rho_n^{S,P}(v)$. Let $\{e_0,e_1\}$ be the standard basis of $V=\mathbb{C}^2$. Then:
\begin{gather*}
S^{\pm1}(e_i\otimes e_j)=z^{\pm\delta_{ij}}e_{1-j}\otimes e_{1-i}\;\;\;\textrm{and}\;\;\;
P(e_i\otimes e_j)=e_j\otimes e_i,
\end{gather*}
where $\delta_{ij}$, $1\leq i,j \leq 2$, denotes the Kronecker delta. Thus, along each strand, the basis index changes from $i$ to $1-i$ at a classical crossing and remains unchanged at a virtual crossing, as illustrated in Figure~\ref{fig-evolution-basis-indices}:
\begin{figure}[H]
\centering
\begin{tikzpicture}[scale=0.9,thick]

\begin{scope}
    \draw (0,1.5)--(1.5,0);
    \draw (1.5,1.5)--(0.85,0.85);
    \draw (0.65,0.65)--(0,0);

    \node[above] at (0,1.5) {$i$};
    \node[above] at (1.5,1.5) {$j$};
    \node[below] at (0,0) {$1-j$};
    \node[below] at (1.5,0) {$1-i$};
    \node at (0.75,-0.65) {$S$};
\end{scope}

\begin{scope}[xshift=3.5cm]
    \draw (0,1.5)--(1.5,0);
    \draw (1.5,1.5)--(0,0);
    \draw (0.75,0.75) circle[radius=0.18cm];

    \node[above] at (0,1.5) {$i$};
    \node[above] at (1.5,1.5) {$j$};
    \node[below] at (0,0) {$j$};
    \node[below] at (1.5,0) {$i$};
    \node at (0.75,-0.65) {$P$};
\end{scope}

\end{tikzpicture}
\caption{Evolution of the basis indices at a classical crossing (left) and a virtual crossing (right).}
\label{fig-evolution-basis-indices}
\end{figure}
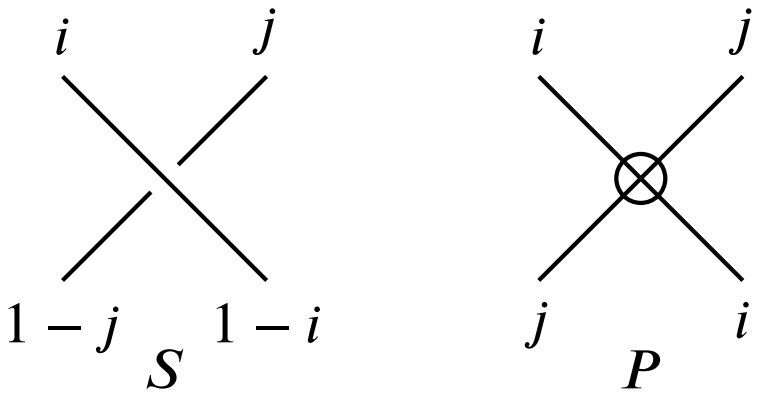
For $\mathbf{i}=(i_1,\ldots,i_n)\in\{0,1\}^n$, set $e_{\mathbf{i}}=e_{i_1}\otimes\cdots\otimes e_{i_n}$. So, we have
$\rho_n^{S,P}(v)e_{\mathbf{i}}=z^{a_v(\mathbf{i})}e_{\pi_v(\mathbf{i})},$ 
where $\pi_v$ is a permutation of $\{0,1\}^n$ and $a_v(\mathbf{i})\in\mathbb{Z}$ is the sum of the exponents contributed by the successive crossings, since $S^{\pm1}$ and $P$ are monomial matrices. So, we obtain  $\operatorname{Tr}(\rho_n^{S,P}(v))=\sum_{\pi_v(\mathbf{i})=\mathbf{i}}z^{a_v(\mathbf{i})}.$\\
Suppose that the closure of $v$ is a knot $K$ and that the resulting diagram has $N$ classical crossings. The condition $\pi_v(\mathbf{i})=\mathbf{i}$ means that the corresponding indices agree at the top and bottom of the braid. Starting with an index $i\in\{0,1\}$ and traversing the closed braid, the index after $r$ classical crossing encounters is $i+r\pmod 2$. Since there are $2N$ such encounters, the initial index is recovered. As $K$ has a single component, all indices are determined by $i$. Consequently, $\#\{\mathbf{i}\in\{0,1\}^n:\pi_v(\mathbf{i})=\mathbf{i}\}=2.$\\
For a classical crossing $c$, let $m_c$ denote the number of classical crossing encounters between its two occurrences when traversing the closed braid, and let $i_c,j_c$ denote its two incoming indices. Then $j_c\equiv i_c+m_c+1\pmod 2,$
so that $\delta_{i_cj_c}=1$ if and only if $m_c$ is odd, as illustrated in Figure~\ref{fig-odd-writhe-indices}:
\begin{figure}[H]
\centering
\begin{tikzpicture}[scale=0.95]

\begin{scope}
    \draw[thick,-{Stealth}] (0,0)--(7,0);

    \foreach \x/\name in {1/c,3.5/b,6/c}{
        \fill (\x,0) circle[radius=1.5pt];
        \node[above=9pt] at (\x,0) {$\name$};
    }

    \node[above] at (0.5,0) {$i$};
    \node[above] at (2.25,0) {$1-i$};
    \node[above] at (4.75,0) {$i$};
    \node[above] at (6.5,0) {$1-i$};

    \draw[decorate,decoration={brace,mirror,amplitude=4pt}]
    (1,-0.15)--(6,-0.15)
    node[midway,below=6pt] {$m_c=1$};

    \node[left] at (0,0) {\small Odd:};
    \node[right] at (7,0) {$i_c=j_c$};
\end{scope}

\begin{scope}[yshift=-1.8cm]
    \draw[thick,-{Stealth}] (0,0)--(7,0);

    \foreach \x/\name in {1/c,2.65/a,4.35/b,6/c}{
        \fill (\x,0) circle[radius=1.5pt];
        \node[above=9pt] at (\x,0) {$\name$};
    }

    \node[above] at (0.5,0) {$i$};
    \node[above] at (1.825,0) {$1-i$};
    \node[above] at (3.5,0) {$i$};
    \node[above] at (5.175,0) {$1-i$};
    \node[above] at (6.5,0) {$i$};

    \draw[decorate,decoration={brace,mirror,amplitude=4pt}]
    (1,-0.15)--(6,-0.15)
    node[midway,below=6pt] {$m_c=2$};

    \node[left] at (0,0) {\small Even:};
    \node[right] at (7,0) {$i_c\neq j_c$};
\end{scope}

\end{tikzpicture}
\caption{Evolution of the basis index between the two occurrences of a classical crossing $c$ along the closed braid, illustrated for $m_c=1$ and $m_c=2$.}
\label{fig-odd-writhe-indices}
\end{figure}
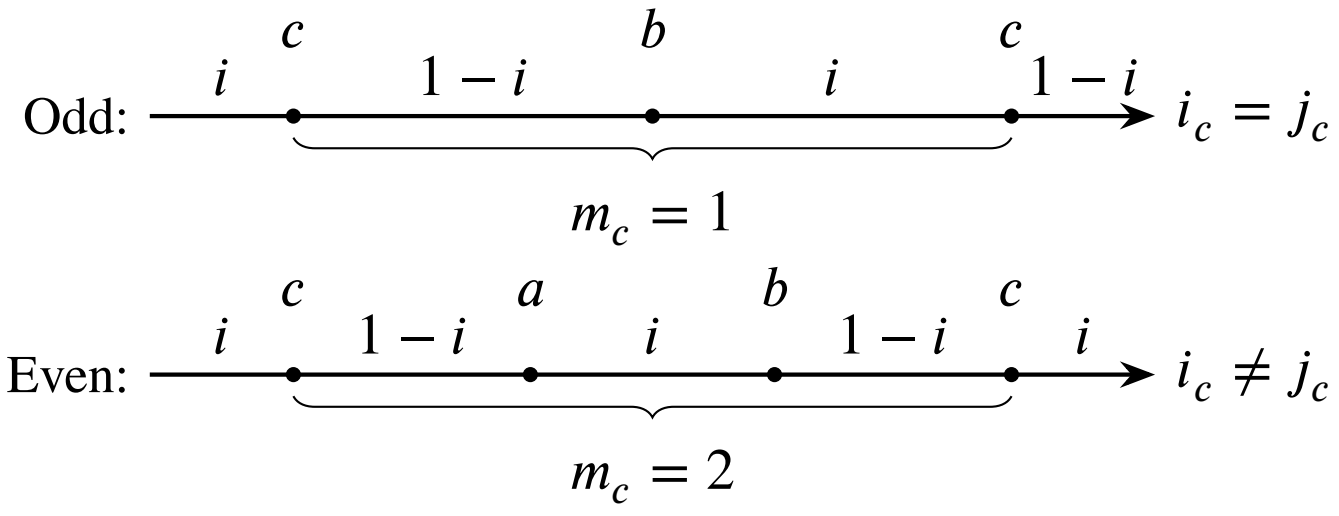
Denoting by $\varepsilon(c)$ the sign of $c$, we have $a_v(\mathbf{i})=\sum_c\varepsilon(c)\delta_{i_cj_c}
=\sum_{c\text{ odd}}\varepsilon(c)=J_{\mathrm{odd}}(K)$, for each fixed point $\mathbf{i}$ of $\pi_v$, where the first sum runs over all classical crossings of the diagram. Since the odd writhe is even \cite{kauffman2004selflinking}, we conclude that $I_n^{R_{1,4},P}(v)
=\operatorname{Tr}(\rho_n^{S,P}(v))
=2z^{J_{\mathrm{odd}}(K)}
=2\left(\frac{pq}{k^2}\right)^{J_{\mathrm{odd}}(K)/2}.$

\printbibliography
\end{document}